\documentclass[a4paper, 10pt]{amsart}

\usepackage{ifpdf}
\ifpdf 
    \usepackage[pdftex]{graphicx}   
    \usepackage[pdftex,
    plainpages=false,
    breaklinks=true,
    colorlinks=true,
    pdftitle={My Document},
    pdfauthor={My Good Self}
]{hyperref}
\else 
    \usepackage{graphicx}       
    \usepackage{hyperref}       
\fi 

\usepackage{glossaries}
\usepackage{glossary-mcols}

\usepackage{amsfonts}
\usepackage{amsmath}
\usepackage{amssymb}
\usepackage{verbatim}
\usepackage{amsopn}
\usepackage[english]{babel}
\usepackage{amsthm}
\usepackage{enumerate}
\usepackage{mathrsfs}	
\usepackage{mathtools}
\usepackage{color}

\date{\today}

\theoremstyle{definition} \newtheorem{definition}{Definition}[section]
\theoremstyle{definition} \newtheorem{remark}[definition]{Remark}
\theoremstyle{plain} \newtheorem{lemma}[definition]{Lemma}
\theoremstyle{plain} \newtheorem{proposition}[definition]{Proposition}
\theoremstyle{plain} \newtheorem{theorem}[definition]{Theorem}
\theoremstyle{plain} \newtheorem{corollary}[definition]{Corollary}
\theoremstyle{definition} 
\theoremstyle{plain} 

\DeclareMathOperator{\conv}{conv}

\DeclareMathOperator{\sign}{sign}

\newcommand{\R}{\mathbb{R}}

\newcommand{\Z}{\mathbb{Z}}
\newcommand{\TV}{\text{\rm Tot.Var.}}
\newcommand{\I}{\textbf{I}}

\newcommand{\e}{\mathbf e}
\newcommand{\bfd}{\mathbf d}

\newcommand*{\comme}[1]{\textcolor{blue}{#1}}

\newcommand{\ve}{\varepsilon}
\newcommand{\bfg}{\mathbf{g}}
\newcommand{\supp}{\mathrm{supp}}
\makeglossaries
\newglossaryentry{R}{name={\ensuremath{\mathbb{R}}},sort={R},description={real numbers}}
\newglossaryentry{R+}{name={\ensuremath{\mathbb{R}^+}},sort={R+},description={strictly positive real numbers}}
\newglossaryentry{Rd}{name={\ensuremath{\mathbb{R}^d}},sort={Rd},description={$d$-dimensional real vector space}}
\newglossaryentry{Rdnorm}{name={\ensuremath{|\cdot|}},sort={normRd},description={norm in $\R^d$}}
\newglossaryentry{t}{name={\ensuremath{t}},sort={t},description={time coordinate}}
\newglossaryentry{x}{name={\ensuremath{x}},sort={x},description={space coordinate}}
\newglossaryentry{y}{name={\ensuremath{y}},sort={y},description={space coordinate}}
\newglossaryentry{w}{name={\ensuremath{w}},sort={w},description={space coordinate}}
\newglossaryentry{z}{name={\ensuremath{z}},sort={z},description={space coordinate}}
\newglossaryentry{u}{name={\ensuremath{u}},sort={u},description={solution to HJ equation}}
\newglossaryentry{H}{name={\ensuremath{H}},sort={H},description={convex Hamiltonian}}
\newglossaryentry{u0}{name={\ensuremath{u_0}},sort={u0},description={initial datum for HJ}}
\newglossaryentry{Lip}{name={\ensuremath{M}},sort={M},description={Lipschitz constant of $u_0$}}
\newglossaryentry{L}{name={\ensuremath{L}},sort={L},description={Lipschitz constant of $u_0$}}
\newglossaryentry{p}{name={\ensuremath{p}},sort={p},description={Hamiltonian variable}}
\newglossaryentry{q}{name={\ensuremath{q}},sort={q},description={Lagrangian variable}}
\newglossaryentry{g}{name={\ensuremath{g}},sort={g},description={generig function}}
\newglossaryentry{C}{name={\ensuremath{C}},sort={C},description={generic constant}}
\newglossaryentry{Lambda}{name={\ensuremath{\Lambda}},sort={Lambda},description={speed of propagation}}
\newglossaryentry{subdiff}{name={\ensuremath{\nabla^- u}},sort={subdiff},description={subdifferential of the function $u$}}
\newglossaryentry{u+}{name={\ensuremath{u^+}},sort={u+},description={solution in duality at $t=1$}}
\newglossaryentry{u-}{name={\ensuremath{u^-}},sort={u-},description={solution in duality at $t=0$}}
\newglossaryentry{Opt}{name={\ensuremath{R}},sort={R},description={Set of optimal rays}}
\newglossaryentry{Rx}{name={\ensuremath{R_x}},sort={Rx},description={optimal rays arriving in $x$}}
\newglossaryentry{Ry}{name={\ensuremath{R_y}},sort={Ry},description={optimal rays starting from $y$}}
\newglossaryentry{Px}{name={\ensuremath{P_{X_i}}},sort={PX},description={projection on $X$}}
\newglossaryentry{frakd}{name={\ensuremath{\mathfrak d}},sort={dfrak},description={pesudo-distance for $L$-monotone functions}}
\newglossaryentry{tildeLz}{name={\ensuremath{\tilde L_{\bar z}}},sort={tildeLbarz},description={auxilliary convex Lagrangian}}
\newglossaryentry{phiih}{name={\ensuremath{phi_i(h)}},sort={phiih},description={$i$-th diameter of $\mathfrak d^{-1}(h)$}}
\newglossaryentry{f}{name={\ensuremath{f}},sort={f},description={generic function}}
\newglossaryentry{conv_A}{name={\ensuremath{\conv A}},sort={convexA},description={convex envelope of the set $A \subset \R^d$}}
\newglossaryentry{mathcal_C}{name={\ensuremath{\mathcal C}},sort={calligrC},description={dependence set for the Lax formula}}

\numberwithin{equation}{section} 

\title[Compactness estimates for general HJ]{Compactness estimates for solutions to Hamilton-Jacobi 
equations with general strictly convex Hamiltonians}

\author{Stefano Bianchini$^{(1)}$}
\address{$^{(1)}$ SISSA, Via Bonomea 265, 34136 Trieste, Italy}
\email{bianchin@sissa.it}

\author{Khai T. Nguyen$^{(2)}$}
\address{$^{(2)}$  Department of Mathematics, North Carolina State University,
Raleigh, NC 27695, USA}
\email{tnguye45@ncsu.edu}

\begin{document}

\begin{abstract}
We study the quantitative compactness of solutions to Hamilton-Jacobi equations with smooth, strictly convex Hamiltonians
\begin{equation*}
u_t(t,x)  + H(\nabla u(t,x)) = 0, \quad u(0,x) = u_0.
\end{equation*}
For a class of Lipschitz initial data $u_0$ with $\mathrm{Lip}(u_0)\leq M$, we establish explicit estimates on the Kolmogorov $\varepsilon$-entropy of the set of solutions at time $t=1$. Our results extend previous estimates for uniformly convex Hamiltonians, where the gradients of solutions are known to have bounded variation. Key ingredients in our analysis include the Lipschitz regularity of generalized monotone multivalued maps, established via the Cayley transform, and the regularity estimates of optimal rays. 
\end{abstract}

\maketitle
\section{Introduction}
\label{S:Introduction}
Consider a first-order Hamilton-Jacobi equation in $\R^+ \times \R^d$
\begin{equation}
\label{Equa:HJ_equation_0}
\partial_t u(t,x) + H(\nabla u(t,x)) = 0,\qquad (t,x)\in \R^+ \times \R^d,
\end{equation}
where $u: \R^+ \times \R^d\to\R$, $\nabla u=(u_{x_1},\dots, u_{x_d})$, and $H:\R^d\to\R$ is a strictly convex and coercive Hamiltonian. Due to the nonlinear dependence of the characteristic speeds on the gradient of the solution, in general a classical solution u will develop singularities, and the gradient $\nabla u$ will become discontinuous in finite time. To cope with this difficulty, the concept of viscosity solution was introduced by Crandall and Lions in \cite{CL}. For every Lipschitz initial datum $u(0,\cdot)=\gls{u0}$, it is known from  \cite{Hopf} that   the viscosity solution \gls{u} to \eqref{Equa:HJ_equation_0} can be written by means of the Lax formula 
\begin{equation*}
u(t,x) = \min_{y \in \R^d} \bigg\{ u_0(y) + t L \bigg( \frac{x-y}{t} \bigg) \bigg\},
\end{equation*}
with the Lagrangian \gls{L} being the Legendre transform of $H$ which is defined by 
\begin{equation*}
L(q)=\sup_{p\in \R^d} \{q\cdot p-H(p)\},\qquad q\in\R^d.
\end{equation*}
For a fixed  $R_0,M>0$, consider the set of Lipschitz initial data  with compact support
\begin{equation*}
\mathcal{U}^0_{[R_0,M]}:=\{v:\R^d\to\R:\mathrm{supp}(v)\subseteq B^{d}_{R_0}(0), |v(x)-v(y)|\leq M |x-y|\},\qquad 
\end{equation*}
it is fairly easy to  show that the set of solutions at a fixed time $t>0$ corresponding to initial data in $\mathcal{U}^0_{[R_0,M]}$  is locally compact in $W^{1,1}(\R^d)$. A natural question is how to quantify this compactness in terms of the Kolmogorov $\varepsilon$-entropy, introduced by Kolmogorov and Tikhomirov in \comme{\cite{KT}}.
\begin{definition}
{\it Let $(E,\rho)$ be a metric space and let $K$ be a totally bounded subset of $E$. For every $\varepsilon>0$, let $\mathcal{N}_{\ve}(K|E)$ be  the minimal number of sets in a covering of $K$ by subsets of $E$ having 
diameter no larger than $2\ve$. Then  the $\ve$-entropy of $K$ is defined as
\begin{equation}\label{Komo}
\mathcal{H}_{\ve}(K|E):=\log_2\mathcal{N}_{\ve}(K|E).
\end{equation}
In other words, it is the minimum number of bits needed to represent a point in a given
set $K$ in the space $E$, up to an accuracy $\ve$ with respect to the metric $\rho$.}
\end{definition}
\noindent The first results on the $\ve$-entropy for sets of viscosity solutions of (\ref{Equa:HJ_equation_0}) were obtained in \cite{ACN1,ACN2}. The authors proved that the minimal number of bits needed to represent a viscosity solution of (1.1) up to an accuracy $\ve$ with respect to the $W^{1,1}$-distance is of the order $\ve^{-d}$ under the strongly convex condition on  $H$. There the main idea was to provide controllability results for Hamilton-Jacobi equations and a compactness result for a class of semiconcave functions. However, such a gain of BV regularity does not hold for (\ref{Equa:HJ_equation_0}) with a general strictly convex Hamiltonian $H$ and the previous approach to finding $\ve$-entropy of the solution set cannot be applied. More recently, in \cite{BDN}, we established a BV bound for the slope of optimal ray $DH(\nabla u(t,\cdot))$ for $t>0$ under the assumption that the Hamiltonian \(H\) is uniformly directionally convex.  Based on this result, we derived sharp estimates on the metric entropy of sets of solutions in \(W^{1,1}(\mathbb R^d)\). On the other hand, we constructed a counterexample in two dimensions showing that $DH(\nabla u(t,\cdot))$ may fail to belong to $BV_{\mathrm{loc}}$ for $t>0$ when $H$ is strictly convex but not uniformly directionally convex
\[
H(p_1,p_2)~=~p_1^4+p_2^2,\qquad (p_1,p_2)\in\mathbb R^2.
\]
In this paper, we develop a new approach to estimating the $\ve$-entropy of sets of viscosity solutions to (\ref{Equa:HJ_equation_0}) with general strictly convex Hamiltonian.  By applying the scaling transformations $x\mapsto x/t$ and $u\mapsto u/t$, we may restrict our analysis to the fixed time $t=1$. In this setting, the set of optimal rays can be represented by a multivalued map $R$ in duality form, which satisfies the following $L$-monotonicity property:
\begin{equation*}
L(x-y) + L(x'-y') \leq L(x'-y) + L(x-y'),\qquad \forall (x,y),(x',y') \in R.
\end{equation*}
Hence, in Section \ref{S:HJ_general_Lagrangian}, we  investigate the regularity properties of general $L$-monotone multivalued maps. In the Cayley coordinates, we prove in Theorem \ref{Theo:conti_frak_d} that $L$-monotone multivalued maps are $1$-Lipschitz with respect to an auxiliary function $\mathfrak d:\R^d\to[0,\infty)$, which is symmetric, radially nondecreasing, and has convex, symmetric sublevel sets. Although $\mathfrak d$ is not necessarily subadditive, it satisfies a weaker form of the triangle inequality. Building on these results, in Section \ref{S:regul_opt_rays}, we derive regularity estimates for the optimal rays associated with the Hamilton-Jacobi equation (\ref{Equa:HJ_equation_0}). In particular, Proposition \ref{Prop:frak_d_distace} establishes  the piecewise Lipschitz regularity of the slope of optimal rays $DH(\nabla u(t,\cdot))$ with respect to a metric  $\tilde{\mathfrak d}$ constructed from the auxiliary function $\mathfrak d$. Building on this result, in Section \ref{S:compact_L1_rays}, we establish Lusin-type BV regularity for $DH(\nabla u(t,\cdot))$ in Proposition \ref{BV-app}, which in turn yields an upper bound on the $\ve$-entropy of sets of viscosity solutions to (\ref{Equa:HJ_equation_0}). However, this bound is not sharp. By directly estimating the $\ve$-entropy in $L^1(\R^d)$ of a class of $\tilde{\mathfrak d}$-Lipschitz functions, we obtain a sharper bound for the sets of viscosity solutions in Theorem \ref{Theo:comapct_estim_1}. Finally, in Appendix \ref{S:example}, we present several examples illustrating the possible geometric structures of the optimal-ray relation for general Lagrangians. These examples show that the sections of the optimal-ray relation need not be convex and that optimal rays may fail to cover the entire space. Moreover, in Example \ref{Ss:no_complet_subad_frakd}  we demonstrate that the function $\mathfrak d$ defined in (\ref{Equa:frak_d}) is not necessarily subadditive, which motivates the construction of a metric $\tilde{\mathfrak d}$.
\section{Hamilton-Jacobi equation for general strictly convex Lagrangian}
\label{S:HJ_general_Lagrangian}
In this section, we investigate the regularity properties of $L$-monotone multivalued maps using the Cayley transform. These results are then applied to establish regularity properties of the set of optimal rays associated with the Hamilton-Jacobi equation (\ref{Equa:HJ_equation_0}). Without loss of generality, we assume that the convex Hamiltonian \(H\) satisfies
\begin{equation}
\label{Equa:coerciv_H}
H(0)=0,\qquad H\geq 0,\qquad \lim_{|p| \to \infty} \frac{H(p)}{|p|} = \infty.
\end{equation}
The initial datum \gls{u0} is assumed to be Lipschitz continuous with a Lipschitz constant  \gls{Lip}.
\subsection{Lax formula and duality}
\label{Ss:lax_formul}
Recall  that the viscosity solution \gls{u} to \eqref{Equa:HJ_equation_0} can be written by means of the Lax formula 
\begin{equation}
\label{Equa:Lax_formula}
u(t,x) = \min_{y \in \R^d} \bigg\{ u_0(y) + t L \bigg( \frac{x-y}{t} \bigg) \bigg\},
\end{equation}
with the Lagrangian \gls{L} being the Legendre transform of $H$ which is defined by 
\begin{equation*}
L(q)=\sup_{p\in \R^d} \{q\cdot p-H(p)\}.
\end{equation*}
By (\ref{Equa:Lax_formula}), the solution $u(t,x)$ has the same Lipschitz constant  $M$ of the initial data $u_0$. Moreover, we define the dependence set of the point $(t,x)$
\begin{equation*}
\gls{mathcal_C}_{(t,x)} := \underset{y\in \R^d}{\mathrm{argmin}} \bigg\{ u_0(y) + t L \bigg( \frac{x-y}{t} \bigg) \bigg\}.
\end{equation*}
By \eqref{Equa:coerciv_H} and \eqref{Equa:Lax_formula}, it follows that
\begin{equation*}
\mathcal C_{(t,x)} \subset x - t \big\{ q : |\nabla L(q)| - M  \leq 0 \big\}.
\end{equation*}
In particular, the speed of propagation
\begin{equation*}
\sup_{x,y \in \R^d} \bigg\{ \left|\frac{x-y}{t}\right|: y \in \mathcal C_{(t,x)} \bigg\}
\end{equation*}
is controlled by
\begin{equation}\label{Lambda}
\gls{Lambda} :=\sqrt{2} \max \big\{ |q| : |\nabla L(q)| \leq M \big\}.
\end{equation}

\subsubsection{Duality solutions and optimal rays}
\label{Sss:duality_solutions}
In this subsection, we fix $t=1$; the general case follows by the scaling $x \mapsto x/t$, $y \to y/t$, $u_0 \to u_0/t$, $u \to u/t$, since trivially
\begin{equation*}
\frac{u(1,x/t)}{t} = \frac{u_0(y/t)}{t} + L \bigg( \frac{x-y}{t} \bigg).
\end{equation*}
Define the solutions in duality \gls{u-}, \gls{u+} as
\begin{equation*}
u^+(x) := \min_{y\in\R^d} \big\{ u_0(y) + L(x-y) \big\}, \qquad u^-(y) := \max_{x\in\R^d} \big\{ u^+(x) - L(x-y) \big\},
\end{equation*}
with $u^+(\cdot)=u(1,\cdot)$ being the solution of  (\ref{Equa:HJ_equation_0}) at time $t=1$. It is a well known fact that these are in duality, i.e. such that 
\begin{equation*}
u^+(x)=\min_{y\in\R^d} \big\{ u^-(y) + L(x-y) \big\}.
\end{equation*}
The set of optimal rays is the multifunction $R$ given by
\begin{equation}
\label{Equa:R_optimal_ray_rel}
\gls{Opt} := \big\{ (x,y)\in\R^{d}\times\R^d : u^+(x) = u^-(y) + L(x-y) \big\}.
\end{equation}
For every $x,y\in \R^d$, the sections
\[
\gls{Rx}=\{x-y~:~(x,y)\in R\}\qquad\mathrm{and}\qquad \gls{Ry}=\{y-x~:~(x,y)\in R\}
\]
are made of the optimal rays arriving in $x$ and of the optimal rays starting from $y$. The set $R_x$ is also called the \emph{$L$-superdifferential} of $u^+$, while the set $R_y$ is the \emph{$L$-subdifferential} of $u^-(y)$.
By the local boundedness of the finite speed of propagation, the set \gls{Opt} is closed. 
%
Moreover, from the Lax formula, one deduces that $R$ is \emph{$L$-cyclically monotone}, i.e., for every $\{(x_i,y_i)\}_{i=1}^n \subset R$ it  holds
\begin{equation*}
\sum_i L(x_i - y_i) \leq \sum_i L(x_{i+1} - y_i), \quad x_{n+1} = x_1.
\end{equation*}
It is also well known that the converse holds; see, e.g., \cite[Theorem 2.7]{GM}.

\begin{lemma} Assume that $R$ is  $L$-cyclically monotone. Fixed $(x_1,y_1)\in R$, the function
\begin{equation*}
u^+(x)~=~\inf_{(x_i,y_i) \in R \ \textrm{finite},\ x_{n+1} = x} \sum_i L(x_{i+1} - y_i) - L(x_i - y_i),
\end{equation*}
and its corresponding $u^-$, denoted by 
\[
u^-(y)~=~\max_{x\in\R^d}\left\{ u^+(x)-L(x-y)\right\},
\]
generates an extension $\overline{R}$ of $R$ which is $L$-cyclically monotone and cannot be further extended.
\end{lemma}
\noindent In what follows, we  consider regularity estimates for the case where the multifunction $R$ is $L$-monotone, i.e., 
\begin{equation*}
L(x-y) + L(x'-y') \leq L(x'-y) + L(x-y'),\quad\forall (x,y),(x',y') \in R.
\end{equation*}
Moreover, we  assume that $R$ is maximal, in the sense it cannot be extended: if $R' \supset R$ and $R'$ is $L$-monotone then $R' = R$. In some cases we will also prove additional regularities for $L$-cyclically monotone functions.

\subsection{Cayley transform}
\label{Ss:cayley_transform}
Consider the Cayley transform, i.e, a rotation by $\pi/4$ in the space $(x,y)$ given by  Alberti-Ambrosio \cite{AA}
\begin{equation}
\label{eq:Cayley}
w = \frac{x+y}{2}, \ z = \frac{x-y}{2}, \qquad x = w + z, \ y = w-z.
\end{equation}
Equivalently, $w$ is the point where an optimal ray crosses $t=1/2$, and $z$ is half of the optimal ray direction. For an $L$-monotone function $R$, one obtains that the $L$-monotonicity becomes the relation
\begin{equation}
\label{Eq:cayley_L_mono}
L(2z) + L(2z') \leq L(z + z' + w' - w) + L(z + z' - w' + w).
\end{equation}
Hence, for every $w,z\in\R^d$, we define the sections
\[
R_w~\doteq~\{z'\in\R^d:(w,z')\in R\},\qquad R_z~\doteq~\{w'\in\R^d:(w',z)\in R\}.
\]
\begin{lemma}
\label{Lem:cayley_R}
In the $(w,z)$ coordinates, for every $w\in\R^d$, the section  $R_w$ is a closed set contained in an exposed face of $L$, i.e.  
\[
2 R_w~\subset~\big\{x\in\R^d~:~ L(x) = \alpha + \beta \cdot x \big\}
\]
for some $\alpha \in \R$, $\beta \in \R^d$.
\end{lemma}

%
%
\begin{proof}
From \eqref{Eq:cayley_L_mono} one obtains that if $z,z' \in R_w$ then
\begin{equation*}
L(2z) + L(2z')~\leq~2L(z + z').
\end{equation*}
The convexity of $L$ implies that 
\[
L(2z)+L(2z')~=~2L(z + z')\qquad\forall z,z'\in R_w.
\]
Thus, $R_w$ is contained in an exposed face of $L$.
\end{proof}
\begin{remark}
In general $R_w$ is not convex, see Example \ref{Ss:Rw_not_convex}.
\end{remark}
\begin{corollary}
\label{Cor:L_strictly_conv_R_funct}
If $L$ is strictly convex then $R_{w}$ is (the graph of, recall the ambiguity between functions and graphs) a continuous function $z = R(w)$.
\end{corollary}

\begin{proof}
The strict convexity of $L$ implies that every exposed face of $L$ is a single point.  Thus, the result follows from the closedness of $R$  and the uniform boundedness of $z=R(w)$.
\end{proof}

However also in this case the domain $P_w R$ is not the whole $\R^d$, see Example \ref{Ss:domain_R_wz}. Example \ref{Sss:no_segments_complet} shows that it is also impossible to fill the gaps with segments (not pretending to be $L$-monotone).

\subsubsection{Continuity estimate in Cayley coordinates}
\label{Sss:cayley_continuity}

Rewrite the relation  \eqref{Eq:cayley_L_mono}   for $L$-monotonicity as
\begin{equation*}
L \big( z + z' + (z'-z) \big) + L \big( z+z' - (z'-z) \big)~\leq~L \big( z + z' + (w' - w) \big) + L \big( z + z' - (w' - w) \big).
\end{equation*}
Recalling (\ref{Lambda}), we are only interested for values $2z = x - y$ and $2z'=x'-y'$ such that $|2z|,|2z'|\leq \Lambda$.
Thus, we define  the function $\gls{frakd}:\R^d\to[0,\infty)$ by 
\begin{equation}\label{Equa:frak_d}
\gls{frakd}(\overline{w}) = \max \Big\{ |z| : |z| + |\bar z| \leq \Lambda \ \text{and} \ L(\bar z + \overline{w}) + L(\bar z - \overline{w}) \geq L(\bar z + z) + L(\bar z - z) \Big\}.
\end{equation}
\begin{proposition}
\label{Prop:distance_def}
Assume that $L$ is strictly convex. Then the function $\mathfrak{d}:\R^d\to [0,\infty)$ satisfies the following properties:
\begin{enumerate}
\item \label{Point_1_prof_distance_def} the map $\R^+ \ni t \mapsto \mathfrak d(t \overline{w})$ is increasing and $\mathfrak d(\overline{w}) = \mathfrak d(-\overline{w})$;
\item \label{Point_2_prof_distance_def} $\min\{|\overline{w}|,\Lambda\} \leq \mathfrak d(\overline w) \leq \Lambda$;
\item \label{Point_3_prof_distance_def} the sublevel sets $\{\mathfrak d \leq h\}:=\{\overline{w}\in\R^d:\mathfrak d(\overline{w})\leq h\}$ are closed, convex, symmetric w.r.t. $\overline{w} = 0$;
\item  \label{Point_4_prof_distance_def} if $\mathfrak d(\overline{w}), \mathfrak d(\overline{w}') \leq h$ then $\mathfrak d(\overline{w} + \overline{w}') \leq 2h$.
\end{enumerate}
\end{proposition}

\begin{proof}
{\it Proof of Point \eqref{Point_1_prof_distance_def}.} The symmetry $\mathfrak d(\overline{w}) = \mathfrak d(-\overline{w})$ is straightforward from the definition \eqref{Equa:frak_d}, which satisfies the same symmetry in $\overline{w}$ and $z$. For every $\bar{z}\in \R^d$, define the convex nonnegative and even function \gls{tildeLz} by
\begin{equation}
\label{Equa:T-L}
\tilde L_{\bar z}(q) :=L(\bar z+ q)+L(\bar z-q)-2L(\bar z),\qquad\forall q\in\R^d,
\end{equation}
we have that
\begin{equation}
\label{Equa:frak_d2}
\mathfrak d(\overline{w}) = \max \Big\{ |z| :   \tilde L_{\bar z}(\overline{w}) \geq \tilde L_{\bar z}(z), \quad  |\bar z| \leq \Lambda-|z| \Big\}.
\end{equation}
Since $\tilde L_{\bar z}$ is convex with $\tilde L_{\bar z}(0) = 0$, $0 \in \partial^- \tilde L_{\bar z}(0)$, the function $\R^+ \ni t\mapsto \tilde L_{\bar z}(t\overline{w})$ is increasing, so that Point \eqref{Point_1_prof_distance_def}  holds.

\medskip

\noindent{\it Proof of Point \eqref{Point_2_prof_distance_def}.} By the definition of $\mathfrak d$, it is clearly bounded by $\Lambda$. Moreover, if $|\overline{w}| \leq \Lambda$ then 
\begin{equation*}
\mathfrak d(\overline{w}) \geq |\overline{w}|\qquad \text{by choosing} \ \bar z = 0, z = \overline{w}.
\end{equation*}
Otherwise, if $|\overline{w}| \geq \Lambda$ then by the increasing property of  $\mathfrak d$ in Point \eqref{Point_1_prof_distance_def}, we have
\begin{equation*}
\mathfrak d(\overline{w}) \geq \mathfrak d((\Lambda/|\overline{w}|) \overline{w}) \geq \Lambda.
\end{equation*}
Hence, $\mathfrak d(\overline{w})=\Lambda$ and this completes Point \eqref{Point_2_prof_distance_def}.

\medskip

\noindent{\it Proof of Point \eqref{Point_3_prof_distance_def}.} For a fixed $0 \leq h < \Lambda$, from \eqref{Equa:frak_d2} it holds 
\begin{equation*}
\overline{w}\in\{ \mathfrak d \leq h \}\quad\Longleftrightarrow\quad \tilde L_{\bar z}(\overline w)<\tilde L_{\bar z}(z)\quad\forall |z|>h, |\bar z| \leq \Lambda-|z|.
\end{equation*}
Again, by continuity of $\tilde L_{\bar z}(z)$ and the increasing property of the map $\R^+ \ni t \to L_{{\bar z}}(tz)$, the above condition is equivalent to 
\begin{equation}
\label{Equa:not_in_frakd_ls_h}
\overline{w}\in\{ \mathfrak d \leq h \}\quad\Longleftrightarrow\qquad \tilde L_{\bar z}(\overline w) \leq \tilde L_{\bar z}(z)\qquad\forall |z|= h, |\bar z| \leq \Lambda - h.
\end{equation}
Define the nonnegative function 
\begin{equation*}
\mathcal H_{\bar{z}}(h)~:=~\min_{z\in\partial B^d_h(0)}~\tilde{L}_{\bar{z}}(z),
\end{equation*}
then the $h$-sublevel set of $\mathfrak d$ can be written as 
\begin{equation*}
\{ \mathfrak d \leq h \}=\bigcap_{\bar{z}\in B^d_{\Lambda-h}(0)}~\tilde{L}^{-1}_{\bar z}([0,\mathcal H_{\bar{z}}(h)]).
\end{equation*}
Since the set $\tilde{L}^{-1}_{\bar z}([0,\mathcal H_{\bar{z}}(h)])$  is closed, convex and symmetric w.r.t. $\overline{w}=0$ for every $\bar{z}\in \R^d$, one obtains Point \eqref{Point_3_prof_distance_def}.

\medskip

\noindent{\it Proof of Point \eqref{Point_4_prof_distance_def}.} To complete the proof of this proposition, suppose we can prove that for every $\overline{w}\in \{\mathfrak d \leq h\}$, it holds
\begin{equation}
\label{Equa:sibaddit_level_frakd}
\tilde L_{\bar z}(2\overline w)\leq \tilde L_{\bar z}(2z)\qquad\forall |z| = h, |\bar z| \leq \Lambda - 2h.
\end{equation}
From (\ref{Equa:not_in_frakd_ls_h}), this is equivalent to
\begin{equation*}
2 \{\mathfrak d \leq h\}\subset\{\mathfrak d \leq 2h\}.
\end{equation*}
By the convexity of $\{\mathfrak d \leq h\}$, it follows that 
\begin{equation*}
\overline{w}+\overline{w}'=2\frac{\overline{w}+\overline{w}'}{2}\in 2\{\mathfrak d \leq h\}\qquad\forall \overline{w},\overline{w}'\in \{\mathfrak d \leq h\},
\end{equation*}
which gives Point \eqref{Point_4_prof_distance_def}.

To prove \eqref{Equa:sibaddit_level_frakd}, fix $z,\bar z$ with $|z| = h, |\bar z| \leq \Lambda - 2h$, for every $\overline{w}\in \{\mathfrak d \leq h\}$ we consider four points
\begin{equation*}
\bar z_1 = \bar z + \overline w, \quad \bar z_2 = \bar z + z, \quad \bar z_3 = \bar z - \overline w, \quad \bar z_4 = \bar z - z.
\end{equation*}
By Point \eqref{Point_2_prof_distance_def}, we have that $|\overline w| \leq h$, so that
\begin{equation}
\label{Equa:Re-1}
\bar z_i \in B^d_{\Lambda - h}(0) \qquad \forall i = \overline{1,4}.
\end{equation}
Hence, \eqref{Equa:not_in_frakd_ls_h} implies the inequalities
\begin{equation}
\label{Equa:Para}
L(\bar z_i + \overline w) + L(\bar z_i - \overline w) \leq L(\bar z_i + z) + L(\bar z_i - z)\qquad\forall i\in \overline{1,4}.
\end{equation}
Adding them and removing the common terms one obtains
\begin{equation*}
L(\bar z + 2\overline w) + L(\bar z - 2\overline w) \leq L(\bar z + 2z) + L(\bar z - 2z).
\end{equation*}
Being $|z|=h$, $|\bar z| \leq \Lambda - 2h$ arbitrary, we conclude that \eqref{Equa:sibaddit_level_frakd} holds.
\end{proof}

A similar proof implies the following corollary.

\begin{corollary}
\label{Cor:weak_buadd_frakd} For any $N\in\mathbb{Z}^+$, it holds
\begin{equation*}
\forall i\in\overline{1,N}\qquad \mathfrak d({\overline{w}_i})\leq h \quad \Longrightarrow \quad \mathfrak d \bigg( \sum_{i=1}^N \overline{w}_i \bigg) \leq N h.
\end{equation*}
\end{corollary}

\begin{proof} One repeats the construction of the proof by partitioning the parallelogram
\begin{equation*}
\bar z \pm N z, \ \bar z \pm N \overline w
\end{equation*}
into $N^2$ parallelogram $\bar z_i \pm z, \bar z \pm \overline w$: the conditions $|\overline w| \leq h = |z|$ and $|\bar z| \leq \Lambda - N h$ imply that the above points are in  $B^d_{\Lambda - h}(0)$, so that (\ref{Equa:Para}) holds.
\end{proof}

\begin{remark}
\label{Rem:why_2_and_sum?}
In the definition of $\mathfrak d$, we impose the condition $|z| + |\bar z| \leq \Lambda$ rather than $|z|, |\bar z| \leq \Lambda/2$ to ensure Point \eqref{Point_4_prof_distance_def}. Indeed, it is fairly easy to see that otherwise (\ref{Equa:Re-1}) would not hold. However, in general, subadditivity of $\mathfrak d$ still fails; see Example \ref{Ss:no_complet_subad_frakd}.
\end{remark}


\begin{lemma}
\label{Lem:frakd_continuous}
Assume that $L$ is strictly convex. Then the function $\mathfrak d$ is continuous and 
\begin{equation*}
\begin{split}
\mathfrak d(0) &= \max \big\{|z|: \tilde L_{\bar z}(z) = 0, |\bar z| \leq \Lambda-|z|\big\} \\
&\leq \max \bigg\{ \frac{1}{2} \mathrm{diam}(F): F \ \text{exposed face of $L$ intersecting $B^d_\Lambda(0)$} \bigg\}.
\end{split}
\end{equation*}
In addition, for every $\overline{w}\in  \{0<\mathfrak{d}<\Lambda\}$, the map $t \mapsto \mathfrak d(t\overline{w})$ is strictly increasing in the interval $\{t>0 : \mathfrak d(t\overline{w}) < \Lambda\}$.
\end{lemma}

\begin{proof}
{\bf 1.} By Point \eqref{Point_3_prof_distance_def} of Proposition \ref{Prop:distance_def} the function $\mathfrak d$ is lower semicontinuous. We now show that $\mathfrak d$ is also upper semicontinuous. Assume, by contradiction, that there exists a sequence  $\{\overline{w}_n\}_{n\geq 1}$ converging to $\overline{w}$ such that for some $\epsilon_0>0$,
\begin{equation*}
\mathfrak d(\overline w_n)\geq\mathfrak d(\overline w)+\epsilon_0\qquad\forall n\geq 1.
\end{equation*}
By \eqref{Equa:frak_d2},  there are $\bar{z}_n,\tilde{z}_n\in \R^d$ such that 
\begin{equation*}
\tilde{L}_{\bar{z}_n}(\overline{w}_n)\geq\tilde{L}_{\bar z_n}(\tilde{z}_n)\quad\mathrm{and}\quad |\tilde{z}_n|=\mathfrak d(\overline w_n), |\bar z_n| \leq \Lambda - |\tilde z_n|.
\end{equation*}
Without loss of generality, we assume that $\displaystyle{\lim_{n\to\infty}\bar{z}_n=\bar{z}}$ and $\displaystyle{\lim_{n\to\infty}\tilde{z}_n = \tilde{z}}$. By the continuity of the map $(w,z)\mapsto \tilde{L}_{z}(w)$, we get 
\begin{equation*}
\tilde{L}_{\bar{z}}(\overline{w})\geq\tilde{L}_{\bar z}(\tilde{z})\quad\mathrm{and}\quad |\tilde{z}|\geq \mathfrak d(\overline w)+\epsilon_0,  |\bar z| \leq \Lambda - |\tilde z|,
\end{equation*}
which yields the contradiction $\mathfrak d(\overline w)\geq \mathfrak d(\overline w)+\epsilon_0$. Hence,  $\mathfrak d$ is continuous.
\quad\\
\quad\\
\noindent {\bf 2.} By \eqref{Equa:frak_d2} and the fact that $\tilde{L}_{\bar{z}}$ is nonnegative with $\tilde{L}_{\bar{z}}(0)=0$, we have 
\begin{equation*}
\mathfrak d(0)= \max \big\{|z|: \tilde L_{\bar z}(z) = 0, |\bar z| \leq \Lambda-|z|\big\}.
\end{equation*}
Let $z,\bar z$ be the points where the maximum is reached.  By writing $\tilde L_{\bar z}(z) = 0$ as
 \begin{equation*}
 L(\bar z + z) - L(\bar z) - \xi \cdot z = - \big[ L(\bar z - z) - L(\bar z) + \xi \cdot  z \big], \quad \xi \in \partial^- L(\bar z),
\end{equation*}
we deduce from the convexity of $L$ that 
\begin{equation*}
L(\bar z \pm z) = L(\bar z) \pm \xi \cdot z \qquad \forall \xi \in \partial^- L(\bar z). 
\end{equation*}
Then $\bar z \pm z$ are in the intersection of all exposed faces of $L$ at $\bar z \in B^d_\Lambda(0)$. In particular, $|z|$ cannot be greater than half of the maximal diameter of the exposed faces containing a point in $B^d_\Lambda(0)$.
\quad\\

\noindent {\bf 3.} Now, for any fixed  $\overline{w}\in \{0<\mathfrak{d}<\Lambda\}$,  let $z, \bar z$ such that
\begin{equation*}
\tilde L_{\bar z}(z) = \tilde L_{\bar z}(\overline{w}), \quad |z| = \mathfrak d(\overline{w}), \ |\bar z| \leq \Lambda - |z|.
\end{equation*}
Since $\mathfrak d(\overline{w}) > \mathfrak d(0)$, one obtains
\begin{equation*}
\tilde L_{\bar z}(\overline{w}) > 0=\tilde L_{\bar z}(0).
\end{equation*}
The convexity of  $\tilde L_{\bar z}$ then implies that
\begin{equation*}
\tilde L_{\bar z}(t\overline{w}) > \tilde L_{\bar z}(\overline{w})=\tilde{L}_{\bar{z}}(z) \qquad  \forall t > 1.
\end{equation*}
Hence, by the  continuity of $\tilde L_{z}(w)$, for $0 < \bar \varepsilon,\varepsilon \ll 1$, it  also holds
\begin{equation*}
 \tilde L_{(1 - \bar \varepsilon) \bar z}(t\overline{w})>\tilde L_{(1-\bar \varepsilon)\bar z}((1 +\epsilon) z).
\end{equation*}
Two cases may occur:
\begin{enumerate}
\item If $|\bar z| = 0$ then  we can assume that $(1 + \varepsilon)|z| < \Lambda$;
\item Otherwise, if $|\bar z| \not= 0$ then we can take $\varepsilon = |\bar z|/|z| \bar \varepsilon$ so that
\begin{equation*}
(1 - \bar \varepsilon) |\bar z| + (1+ \varepsilon) |z| = |\bar z| + |z| \leq \Lambda.
\end{equation*}
\end{enumerate}
In both cases, we have that $\mathfrak d(t\overline{w}) \geq (1 + \varepsilon) \mathfrak d(\overline{w})$ and this yields the strictly increasing property of the map $t \mapsto \mathfrak d(t\overline{w})$ in  $\{t>0 : \mathfrak d(t\overline{w}) < \Lambda\}$.

\end{proof}

\noindent For general convex $L$ one may have  $\mathfrak d(0)> 0$. However, from the above lemma and Point \eqref{Point_2_prof_distance_def}, we conclude that

\begin{corollary}
\label{Cor:strictly_convex_distance_0}
If  $L$ is strictly convex then 
\begin{equation*}
\mathfrak d(w) = 0 \quad \Longleftrightarrow \quad w = 0.
\end{equation*}
\end{corollary}

A further property is the following.

\begin{lemma}
\label{Lem:frakd_1_sqrt}

If $D^2 L \geq \lambda \I$ for some $\lambda>0$, then
\begin{equation*}
B^d_{\lambda h^2/(2\eta)}(0) \subset \mathfrak d^{-1}([0,h))\qquad\forall h>0,
\end{equation*}
with $\eta$ being the Lipschitz constant of $L$ in $B^d_\Lambda(0)$.
\end{lemma}

\begin{proof}

From the definition of $\tilde L_{\bar z}$, we have 
\begin{equation*}
\lambda |z|^2 \leq \tilde L_{\bar z}(z) \leq 2 \eta |z|\qquad\forall |z|+|\bar z| \leq \Lambda.
\end{equation*}
Thus, given $\overline w\in B^d_{\lambda h^2/(2\eta)}(0)$, it holds
\begin{equation*}
\tilde{L}_{\bar{z}}(\overline{w})\leq 2\eta|\overline{w}|<\lambda |h^2|\leq\tilde{L}_{\bar{z}}(z)\qquad\forall |z|\geq h, |\bar{z}|\leq \Lambda-|z|,
\end{equation*}
and \eqref{Equa:frak_d2} yields $\mathfrak d(\overline{w})<h$.
\end{proof}

We conclude with the following Theorem.

\begin{theorem}
\label{Theo:conti_frak_d}
The multifunction $\mathcal{R}$ is  $1$-$\mathfrak d$-Lipschitz.
\end{theorem}

\begin{proof} For every  $(w_1,z_1), (w_2,z_2)\in R$, we have 
\begin{equation*}
\tilde{L}_{z_1+z_2}(w_1-w_2)~\geq~\tilde{L}_{z_1+z_2}(z_1-z_2).
\end{equation*}
From (\ref{Lambda}) and (\ref{eq:Cayley}), it follows that $|z_1|, |z_2| \leq \Lambda/(2\sqrt{2})$. In particular, we have that $|z_1+z_2|+|z_1-z_2|\leq \Lambda$, and (\ref{Equa:frak_d2}) yields 
\begin{equation*}
\mathfrak d(w_1-w_2)~\geq~|z_1-z_2|.
\end{equation*}
The proof is complete. 
\end{proof}

\section{Regularity estimates for optimal rays}
\label{S:regul_opt_rays}
In this section, we exploit the previously established regularity with respect to the distance $\mathfrak d$ to estimate the regularity of the optimal rays of the solution $u$ to \eqref{Equa:HJ_equation_0} at $t=1$, under the assumption that the Lagrangian $L$ is strictly convex.  Given Lipschitz initial data $u_0$ with Lipschitz constant $M$, we recall that
\begin{equation*}
u^+(x)= u(1,x) = \min_{y\in\R^d} \big\{ u_0(y) + L(x-y) \big\}, \qquad u^-(y) := \max_{x\in\R^d} \big\{ u^+(x) - L(x-y) \big\}.
\end{equation*}
It is well-known that the set of slopes of backward optimal rays through $(1,x)$, denoted by 
\begin{equation*}
{\bf d}(x):=\{x-y\in \R^d: u^+(x)=u^-(y)+L(x-y)\},
\end{equation*}
reduces to a singleton ${\bf d}(x)=\nabla H(\nabla u(1,x))$ for almost every $x\in \R^d$. By \eqref{Lambda}, the map $\mathbf d(\cdot)$ can be regarded as an element of $L^{\infty}(\mathbb{R}^d)$, with
\begin{equation*}
\|{\bf d}\|_{L^\infty}\leq {\Lambda\over \sqrt{2}} = \max \big\{ |q| : |\nabla L(q)| \leq M \big\}.
\end{equation*}
In the following subsections, we establish the Lipschitz regularity for ${\bf d}$ with respect to a  metric distance constructed from $\mathfrak d$.
\subsection{Area estimate for optimal rays} 
The solution to \eqref{Equa:HJ_equation_0}  at time $t=1$ can be represented as the limit $u(1,x)=u^+(x)=\lim_{n\to\infty} u_n^+(x)$
where the approximate solution $u^+_{n}$ is given by 
\begin{equation*}
u^+_{n}(x) = \min_{y_i\in S^+_n} \big\{ u_{0}(y_i) + L(x-y_i) \big\},\qquad S^+_n:={2^{-n}}\cdot \mathbb{Z}^d.
\end{equation*}
The Voronoi cell for $u^+_{n}$ at time $t=1$ of $y_i\in S^+_n$ is defined by
\begin{equation*}
\Sigma^+_{y_i,n} := \left\{x\in\R^d : u^+_{n}(x) = u_0(y_i) + L(x-y_i)\right\}.
\end{equation*}
Moreover, let $S_n^-$ be a countable set of points on the boundaries of $\Sigma^+_{y_i,n}$ such that 
\begin{equation*}
\bigcup_{y_i\in S_n^+} ~\partial\Sigma^+_{y_i,n} \subseteq \bigcup_{x_j\in S_n^-}B^d_{2^{-n}}(x_j),
\end{equation*}
we can approximate $u^-$ by 
\begin{equation*}
u^-(y)=\lim_{n\to\infty}u^{-}_{n}(y),\qquad u^{-}_{n}(y) =\max_{x_j \in S_n^-} \left\{u^+_{n}(x_j)-L(x_j-y)\right\}.
\end{equation*}
The approximate Voronoi cell at time $t=0$ of $x_j\in S^-_n$ is defined by
\begin{equation*}
\Sigma^-_{x_j,n} := \left\{y\in\R^d : u^{-}_{n}(y) = u^+_{n}(x_j)-L(x_j-y)\right\}.
\end{equation*}

The next Lemma shows that the approximate solutions $u_n^+$ and $u_n^-$ are in duality.  

\begin{lemma}
For every $n\geq 1$, it holds 
\begin{equation}
\label{dual-un}
\begin{cases}
u_n^{-}(y_i)=\max_{x\in\R^{d}}\{u_n^+(x)-L(x-y_i)\}=u_0(y_i)\qquad\forall y_i\in S_n^+~\mathrm{with}~\Sigma_{y_i,n}^+\neq\emptyset\\[2mm]
u^+_{n}(x_j)=\min_{y\in \R^d} \{u^-_{n}(y)+L(x_j-y)\}\qquad\forall x_j\in S_n^-.
\end{cases}
\end{equation}
\end{lemma}
\begin{proof} For every $y_i\in S_n^+$ with $\Sigma_{y_i,n}^+\neq\emptyset$, let $x_{j_0}\in S_n^-\cap \Sigma^+_{y_i,n}$, one has
\begin{eqnarray*}
u_{n}^{-}(y_i)=\max_{x_j\in S_n^-}\left\{u^+_{n}(x_j)-L(x_j-y_i)\right\}~\geq~u^+_{n}(x_{j_0})-L(x_{j_0}-y_i)~=~u_0(y_i).
\end{eqnarray*}
Moreover, since 
\begin{equation*}
u_{n}^+(x)\leq u_0(y_i)+L(x-y_i)\qquad\forall x\in\R^d,
\end{equation*}
one has
\begin{equation*}
u_0(y_i)\geq\max_{x\in\R^d}\left\{u_{n}^+(x)-L(x-y_i)\right\}~\geq~u_{n}^{-}(y_i),
\end{equation*}
which implies the first equality of \eqref{dual-un}. Then, for every $x_j\in S_n^-$, from the definition of $u_n^\pm$, one gets
\begin{equation*}
\begin{split}
u_n^+(x_j)&\leq\min_{y\in\R^n}\{u_n^-(y)+L(x_j-y)\}\leq \min_{y\in S_n^+}\{u_n^-(y)+L(x_j-y)\}\\
&=\min_{y\in S_n^+}\{u_0(y)+L(x_j-y)\}=u_n^+(x_j),
\end{split}
\end{equation*}
and this yields the second inequality of \eqref{dual-un}.
\end{proof}

\begin{lemma}
\label{Lemma: non-intersect}
Given any $y_i\in S^+_{n}$ and $x_j\in S_n^{-}$, let $\bar{y}_{j}\in \Sigma^-_{x_j,n}$ and $\bar{x}_i\in \Sigma^+_{y_i,n}$ be such that $\bar{y}_j\neq y_i$ or $x_j\neq \bar{x}_{i}$. Then, the two segments
\begin{equation*}
 (0,1) \ni t \mapsto (1-t) y_i + t \bar{x}_i \quad \text{and} \quad (0,1) \ni t \mapsto (1-t) \bar{y}_j + t x_j 
 \end{equation*}
have empty intersection.
\end{lemma}
 \begin{proof} 
Assume by a contradiction that for some $t_z\in (0,1)$, it holds
\begin{equation*}
z = t_z\cdot \bar{y}_j+(1-t_z)\cdot x_j~=~ t_z\cdot y_i+(1-t_z)\cdot \bar{x}_i
\end{equation*}
By the optimality condition and (\ref{dual-un}), it holds 
\begin{equation*}
u^+_{n}(\bar{x}_i) - t_z\cdot L\left({\bar{x}_i-z\over t_z}\right)=\min_{y\in S^+_n}\left\{u^-_n(y)+(1-t_z)\cdot L\left({z-y\over 1-t_z}\right)\right\}.
\end{equation*}
and
\begin{equation*}
u_{n}^{-}(\bar{y}_j)+(1-t_z)\cdot L\left({z-\bar{y}_j\over 1-t_z}\right)=\min_{y\in \R^d}\left\{u_{n}^{-}(y)+(1-t_z)\cdot L\left({z-y\over 1-t_z}\right)\right\},
\end{equation*}
Thus, 
\begin{eqnarray*}
u^+_{n}(\bar{x}_i) &=&  t_z\cdot L\left({\bar{x}_i-z\over t_z}\right)+\min_{y\in S_n}\left\{u^-_n(y)+(1-t_z)\cdot L\left({z-y\over 1-t_z}\right)\right\}\cr\cr
&\geq & t_z\cdot L\left({\bar{x}_i-z\over t_z}\right)+\min_{y\in \R^d}\left\{u^-_n(y)+(1-t_z)\cdot L\left({z-y\over 1-t_z}\right)\right\} \cr\cr
&=& t_z\cdot L\left({\bar{x}_i-z\over t_z}\right)+u^-_{n}(\bar{y}_j)+(1-t_z)\cdot L\left({z-\bar{y}_j\over 1-t_z}\right)\cr\cr
\text{(by strict convexity of $L$)} \ &>& L(\bar{x}_i-\bar{y}_{j})+u^-_{n}(\bar{y}_j),
\end{eqnarray*}
and this yields a contradiction.
\end{proof}
\quad\\
For any subset $A$ of the domain of $R$ with $\mathcal{L}^d(A)<\infty$, denote by 
\begin{equation*}
A_t:=\{w+(2t-1)\cdot z(w)~:~ w\in A\}\qquad\forall t\in [0,1].
\end{equation*}

\begin{proposition}
\label{Prop:proj_R_time_t}
For any $t\in [0,1]$, it holds 
\begin{eqnarray*}
\mathcal L^d \big( A_{t} \big) \geq  t^{d}\cdot \mathcal{L}^d(A_1)+(1-t)^{d}\cdot \mathcal{L}^d(A_0)\comme{.}
\end{eqnarray*}
\end{proposition}
\begin{proof} By the inner regularity of Lebesgue measure, we can assume $A$ to be compact. Fixed $t\in (0,1)$ and $n\geq 1$, consider the two sets 
\begin{equation*}
A^+_{t,n} :=\bigcup_{y_i\in S^+_n}~ (1-t)\cdot y_i+t\cdot \big(\Sigma^+_{y_i,n}\cap A_1\big),\qquad A^-_{t,n} :=\bigcup_{x_j\in S^-_n}~ (1-t)\cdot \big(\Sigma^-_{x_j,n}\cap A_{0}\big)+t\cdot x_j.
\end{equation*}
From Lemma \ref{Lemma: non-intersect}, the set $A^+_{t,n}\bigcap A^-_{t,n}$ is at most countable. This implies that 
\begin{eqnarray*}
\mathcal{L}^{d}\left(A_{t,n}:=A^-_{t,n}\bigcup A^+_{t,n}\right) &=& \mathcal{L}^{d}\left(A^-_{t,n}\right)+ \mathcal{L}^{d}\left(A^+_{t,n}\right)\cr\cr
&=&t^{d}\cdot \sum_{y_i\in S^+_n}~\mathcal{L}^{d}\left(\Sigma^+_{y_i,n}\cap A_1\right)+(1-t)^d\cdot \sum_{x_j\in S^-_n}\mathcal{L}^d\left(\Sigma^-_{x_j,n}\cap A_0\right)\\
&=& t^{d}\cdot \mathcal{L}^d(A_1)+(1-t)^{d}\cdot \mathcal{L}^d(A_0).
\end{eqnarray*}
Define $R_n$ as the Cayley transform of the family of rays
\begin{equation*}
\bigg( \bigcup_{y_i \in S^+_n} \{y_i\} \times \Sigma^+_{y_i,n} \bigg) \bigcup \bigg( \bigcup_{x_j \in S^-_n} \Sigma^-_{x_j,n} \times \{x_j\} \bigg)
\end{equation*}
Since $u_n^{\pm}$ converges uniformly to $u^{\pm}$, it follows that $R_n \to R$ in Hausdorff distance. In particular, by a fairly easy argument,
\begin{equation*}
\limsup_{n\to\infty} R_n \cap \{(w,z), w \in A\} \subset R \cap \{(w,z),w \in A\}.
\end{equation*}
Consequently,  $A_{t,n}$ converges in Hausdorff distance to a subset of $A_t$. The upper semicontinuity of the Lebesgue measure w.r.t. Hausdorff convergence then concludes the proof.
\end{proof}
Given any $\bar{t}>0$, let us denote by 
\begin{equation*}
u^-_{\bar{t}}(y):=\max_{x\in \R^d}~\left\{u(\bar{t},x)-\bar{t}\cdot L\left({x-y\over \bar{t}}\right)\right\}\qquad\forall y\in\R^d\,,
\end{equation*}
and
\begin{equation*}
R^{\bar{t}}~=~\left\{(w_{\bar{t}},z_{\bar{t}})=\left({x+y\over 2}, {x-y\over 2}\right):u(\bar{t},x)=u^-_{\bar{t}}(y)+\bar{t}\cdot L\left({x-y\over \bar{t}}\right)\right\}.
\end{equation*}
Here $w_{\bar{t}}$ is the point where an optimal ray crosses $\bar{t}/2$ and $\bar{z}_t$ is half of the corresponding optimal ray. As a consequence of Proposition \ref{Prop:proj_R_time_t}, up to a rescaling one obtains the following corollary. 
\begin{corollary} \label{Prop:proj_R_time_t-bt} For subset $A^{\bar{t}}$ of the domain of $R^{\bar t}$ and $t\in [0,1]$, it holds 
\begin{equation*}
\mathcal{L}^{d}\left(A^{\bar{t}}_t\right)~\geq~ t^{d}\cdot \mathcal{L}^d(A^{\bar{t}}_1)+(1-t)^{d}\cdot \mathcal{L}^d(A^{\bar t}_0),
\end{equation*}
with $A^{\bar{t}}_t:=\left\{w_{\bar t}+(2t-1)\cdot z_{\bar t}:w_{\bar t}\in A^{\bar{t}}\right\}$.
\end{corollary}

\begin{corollary}\label{Area-et1}
 For all $t\in [0,1]$, it holds
\begin{equation*}
\min \big\{ (2t)^d,(2(1-t))^d \big\}\cdot\mathcal{L}^d(A_{1/2})~\leq~\mathcal{L}^d(A_t)~\leq~ \max \big\{ (2t)^d,(2(1-t))^d \big\} \cdot\mathcal{L}^d(A_{1/2}).
\end{equation*}
\end{corollary}
\begin{proof} For any $t\in [1/2,1]$, with the same argument as in Proposition \ref{Prop:proj_R_time_t} applied to the intervals $[1/2,1]$ and $[0,t]$ respectively, one can show that
\begin{equation*}
\begin{cases}
\mathcal{L}^d(A_t)\geq(2t-1)^d\cdot\mathcal{L}^d(A_1)+(2-2t)^d\cdot\mathcal{L}^d(A_{1/2}),\\[2mm]
\mathcal{L}^{d}(A_{1/2})\geq {1\over (2t)^d}\cdot \mathcal{L}^d(A_{t})+\left({2t-1\over 2t}\right)^{d}\cdot\mathcal{L}^d(A_0),
\end{cases}
\end{equation*}
which particularly implies  
\begin{equation*}
(2-2t)^{d}\cdot \mathcal{L}^d(A_{1/2}) ~\leq~\mathcal{L}^d(A_t)~\leq~(2t)^d\cdot\mathcal{L}^d(A_{1/2}).
\end{equation*}
Similarly, we have
\begin{equation*}
(2t)^d\cdot\mathcal{L}^d(A_{1/2}) ~\leq~\mathcal{L}^d(A_t)~\leq~(2-2t)^{d}\cdot \mathcal{L}^d(A_{1/2})\qquad\forall t\in [0,1/2],
\end{equation*}
and this completes the proof.  
\end{proof}

\subsection{Decomposition w.r.t. the regularity of the solution}
\label{Ss:regula_decomp}
Given any time $t>0$, let $t^+(x)$ be the final time of the optimal ray passing through $x$ at time $t$. We can decompose $\R^d$ into the following sets:
\begin{enumerate}
\item $S_t$ denotes the set of end points of the rays;  that is,
\begin{equation*}
S_t = \big\{ x : t^+(x) = t \big\}.
\end{equation*}

\item For $i \in \Z$, let $Q_{i,t}$ be the set whose rays can be continued for $t^+(x) \in t + [2^{i},2^{i+1})$,
\begin{equation*}
Q_{i,t} = \big\{ x : t^+(x) \in t + [2^{i},2^{i+1}) \big\}.
\end{equation*}
\end{enumerate}
Let us consider the decreasing sequence of subsets of $\R^d$
\begin{equation*}
\mathcal{Q}_{i,t}~:=~\bigcup_{j\geq i}Q_{j,t}\qquad\forall i\in \Z,
\end{equation*}
such that 
\[
\R^d~=~S_t~\bigcup~\left(\lim_{i\to-\infty}\mathcal{Q}_{i,t}\right).
\]
Using  the area estimate in Corollary \ref{Prop:proj_R_time_t-bt}, we obtain the following Lemma.
\begin{lemma}\label{Lem:Qi-area} For every $i\in \Z$, it holds
\begin{equation*}
\mathcal L^d \bigg( \mathcal{Q}_{i,t} \cap B^d_{r+\Lambda 2^i}(x) \bigg) \geq \bigg( 1 + \frac{2^{i}}{t} \bigg)^{-d} \mathcal L^d(B^d_r(0))\qquad\forall x\in \R^d, r>0.
\end{equation*}
\end{lemma}
\begin{proof} Set $\bar{t}=t+2^{i}$. Given $x\in\R^d$, we denote by 
\begin{equation*}
A^{\bar{t}}~:=~\left\{w_{\bar{t}}\in\R^d:w_{\bar{t}}+z_{\bar t}(w_{\bar t})\in B^{d}_r(x)\right\},
\end{equation*}
where $w_{\bar t},z_{\bar t}\in R^{\bar{t}}$ is the optimality relation  in the interval $[0,\bar t]$.
Recalling that 
\[
A^{\bar{t}}_{s}~=~\left\{w_{\bar t}+(2s-1)\cdot z_{\bar t}:w_{\bar t}\in A^{\bar{t}}\right\}\qquad\forall s\in [0,1],
\]
we have 
\begin{eqnarray*}
A^{\bar{t}}_1~=~B^{d}_r(x)\qquad\mathrm{and}\qquad A^{\bar{t}}_{s_1}~\subseteq~\mathcal{Q}_{i,t} \cap B^d_{r+\Lambda 2^i}(x)\quad\mathrm{with}\quad s_1={t\over t+2^i}.
\end{eqnarray*}
From Corollary \ref{Prop:proj_R_time_t-bt}, it holds 
\begin{eqnarray*}
\mathcal{L}^d\big(\mathcal{Q}_{i,t} \cap B^d_{r+\Lambda 2^i}(x)\big)&\geq&\mathcal{L}^d\big(A^{\bar{t}}_{s_1}\big)~\geq~s_1^d\cdot \mathcal{L}^d\big(A^{\bar{t}}_1\big)\\
&=&\bigg( 1 + \frac{2^{i}}{t} \bigg)^{-d}\mathcal{L}^d\big(B^{d}_r(x)\big)~=~\bigg( 1 + \frac{2^{i}}{t} \bigg)^{-d}\mathcal{L}^d\big(B^{d}_r(0)\big).
\end{eqnarray*}
The proof is complete.
\end{proof}
As a consequence of the above lemma,  the set $S_t$ has a zero Lebesgue measure. Indeed, for any $r>0$ and $i\in Z$, it holds 
\begin{eqnarray*}
\mathcal{L}^d\left(S_t\bigcap B^d_{r+\Lambda 2^i}(0)\right)&\leq&  \mathcal{L}^d(B^d_{r+\Lambda 2^i}(0))-\mathcal{L}^d\left(\mathcal{Q}_{i,t}\bigcap B^d_{r+\Lambda 2^i}(0)\right)\\
&\leq& \mathcal{L}^d(B^d_{r+\Lambda 2^i}(0))-\bigg( 1 + \frac{2^{i}}{t} \bigg)^{-d} \mathcal L^d(B^d_r(0)).
\end{eqnarray*}
Taking $i$ to $-\infty$, one gets that 
\begin{equation*}
\mathcal{L}^d\left(S_t\bigcap B^d_{r}(0)\right)~\leq~0\qquad\forall r>0,
\end{equation*}
and this yields $\mathcal{L}^d(S_t)=0$.
\quad\\
\quad\\
In the case $t=1$, for simplicity we will set  $\mathcal{Q}_i=\mathcal{Q}_{i,1}$ and $Q_{j}=Q_{j,1}$. For every $r\geq \Lambda$ and $i\geq 0$, it holds 
\begin{equation*}
\begin{split}
\mathcal L^d \bigg(  \mathcal{Q}_{-i} \cap B^d_{r}(x) \bigg)&\geq\big( 1 + 2^{-i} \big)^{-d} \mathcal L^d(B^d_{r-\Lambda 2^{-i}}(0))=\big( 1 + 2^{-i} \big)^{-d}\cdot \left({1}-{\Lambda 2^{-i}\over r}\right)^d\cdot  L^d(B^d_{r}(0))\\
&\geq~\big( 1 + 2^{-i} \big)^{-d}\cdot \left({1}-2^{-i}\right)^d\cdot  L^d(B^d_{r}(0))\geq \left(1-2 d\cdot 2^{-i}\right)\cdot  L^d(B^d_{r}(0))
\end{split}
\end{equation*}
%
\quad\\
The following Lemma establishes the Lipschitz continuity of ${\bf d}$ in $\mathcal{Q}_i$.
\begin{lemma}
\label{Lem:lipschitz_Q_i} For any $i\leq 0$, the function ${\bf d}(x)$ is  $2^{-i}$\comme{-}$\mathfrak d$-Lipschitz in $\mathcal{Q}_{i}=\bigcup_{j\geq i}Q_j$, i.e.
\begin{equation}\label{Equa:Lip-Qi}
|{\bf d}(x)-{\bf d}(x')| \leq 2^{-i}\cdot\mathfrak d(x-x')\qquad\forall x,x'\in\mathcal{Q}_i.
\end{equation}
\end{lemma}
\begin{proof} 

Fixed any $i\leq 0$. By the definition of $\mathcal{Q}_i$, for all $x,x' \in \mathcal Q_i$ one has that $t^+(x),t^+(x')\geq 1+2^{i}$. Thus, the $L$-monotonicity of the solution yields 
\begin{multline*}
L\left(x+2^i\cdot {\bf d}(x)-(x-{\bf d}(x))\over 1+2^{i}\right)+L\left(x'+2^i\cdot {\bf d}(x')-(x'-{\bf d}(x'))\over 1+2^{i}\right)\\
\leq L\left(x+2^i\cdot {\bf d}(x)-(x'-{\bf d}(x'))\over 1+2^{i}\right)+L\left(x'+2^i\cdot {\bf d}(x')-(x-{\bf d}(x))\over 1+2^{i}\right).
\end{multline*}
Equivalently, 
\begin{equation*}
L({\bf d}(x))+L({\bf d}(x'))~\leq~L\left({2^i\cdot {\bf d}(x)+{\bf d}(x')+x-x'\over 1+2^i}\right)+L\left({2^i\cdot {\bf d}(x')+{\bf d}(x)+x'-x\over 1+2^i}\right).
\end{equation*}
Set $z^{\pm}:={{\bf d}(x)\pm {\bf d}(x')\over 2}$ and $w=x'-x$, we have 
\begin{equation*}
L(z^++z^-)+L(z^+-z^-) \leq L\left(z^+ - {1-2^i\over 1+2^i}\cdot z^- - {w\over 1+2^i}\right)+ L\left(z^++{1-2^i\over 1+2^i}\cdot z^-+{w\over 1+2^i}\right).
\end{equation*}
From the definition of $\Tilde{L}_z$ in (\ref{Equa:T-L}), this can be written as 
\begin{equation*}
\tilde{L}_{z^+}(z^-)~\leq~\tilde{L}_{z^+}\left({1-2^i\over 1+2^i}\cdot z^-+{w\over 1+2^i}\right).
\end{equation*}
Since the map $z\to \tilde{L}_{z^+}(z)$ is convex, one gets
\begin{equation*}
\tilde{L}_{z^+}\left({1-2^i\over 1+2^i}\cdot z^-+{w\over 1+2^i}\right) \leq {1-2^i\over 1+2^{i}}\cdot L_{z^+}(z^-)+{2^{i+1}\over 1+2^i}\cdot L\left(w\over 2^{i+1}\right).
\end{equation*}
Thus, 
\begin{equation*}
\tilde{L}_{z^+}(z^-) \leq  {1-2^i\over 1+2^{i}}\cdot \tilde{L}_{z^+}(z^-)+{2^{i+1}\over 1+2^i}\cdot \tilde{L}\left(w\over 2^{i+1}\right),
\end{equation*}
and this implies 
\begin{equation*}
\tilde{L}_{z^+}(z^-) \leq \tilde{L}_{z^+} \left(w\over 2^{i+1}\right).
\end{equation*}
By the definition of $\mathfrak d$ in (\ref{Equa:frak_d2}) and Corollary (\ref{Cor:weak_buadd_frakd}), one obtains that 
\begin{equation*}
{|{\bf d}(x)-{\bf d}(x')|\over 2}=|z^-|~\leq~\mathfrak d\left(w\over 2^{i+1}\right)\leq 2^{-i-1}\cdot \mathfrak d(w)=2^{-i-1}\cdot \mathfrak d(x-x'),
\end{equation*}
which  yields \eqref{Equa:Lip-Qi}.
\end{proof}

\subsection{Construction of the distance from $\mathfrak d$} 
\label{Ss:contruct_distance} 
Recall from Proposition \ref{Prop:distance_def} that  the function $\mathfrak d$  is positive, continuous, subadditive on the set $\{2^j:j \in \Z\}$, i.e., 
\begin{equation*}
2\cdot \{\mathfrak d < 2^{j} \}~\subseteq~\{\mathfrak d < 2^{j+1} \},
\end{equation*}
Moreover, its sublevel sets are symmetric and convex, and  $\{\mathfrak d < h \} \not= \emptyset$ for every $h > 0$. Let us consider the set of numbers having a finite binary presentation
\begin{equation*}
B=\left\{\sum_{j=-n}^{n}c_i\cdot 2^{j}:n\in\mathbb{Z}\quad\mathrm{and}\quad c_i\in\{0,1\}\quad\forall -n\leq j\leq n\right\}.
\end{equation*}
For any $\displaystyle q=\sum_{j=-n_q}^{n_q}c_j\cdot 2^{j}\in B$, denote by 
\begin{equation*}
S_q:=\sum_{j=-n_q}^{n_q}~c_j\cdot \left(\{\mathfrak d <2^{j}\}\cap B_{2^j}(0)\right).
\end{equation*}
It is clear that $S_q$ are open, symmetric and convex sublevel sets of $\R^d$.
\begin{lemma} For any $q,p\in B$, it holds 
\begin{equation}\label{Equa:rela-S-q-p}
S_{p}+S_{q}\subseteq S_{p+q}.
\end{equation}
\end{lemma}
\begin{proof} It's sufficient to prove (\ref{Equa:rela-S-q-p}) for
\begin{equation*}
p~=~\sum_{i=-n_p}^{n_p}c_i\cdot 2^{i}\qquad\mathrm{and}\qquad q~=~ 2^{j_0}\quad\mathrm{for}\quad -n_p\leq j_0\leq n_p.
\end{equation*}
In this case, we have 
\begin{equation*}
p+q=\sum_{i=-n_p}^{j_0-1}c_i 2^{i}+2^{i_0}+\sum_{i=i_0+1}^{n_p}c_i2^{i},
\end{equation*}
where $i_0$ is the number in $\{j_0,\cdots, n_p+1\}$ such that $c_{i_0}=0$ and $c_i=1$ for all $j_0\leq i< i_0$. Hence, 
\begin{equation*}
S_{p+q}=\left(\sum_{i=-n_p}^{j_0-1}c_i\cdot  \left(\{\mathfrak d <2^{i}\right\}\cap B_{2^i}(0)\right)+ \left(\left\{\mathfrak d <2^{i_0}\right\}\cap B_{2^{i_0}}(0)\right)+\left(\sum_{i=i_0+1}^{n_p}c_i\cdot  \left(\left\{\mathfrak d <2^{i}\right\}\cap B_{2^i}(0)\right)\right)
\end{equation*}
By the subadditive property on the set $\{2^j:j \in \Z\}$ of $\mathfrak d$, it holds 
\begin{equation*}
\left\{\mathfrak d <2^{i_0}\right\}\supseteq\left(\sum_{i=j_0}^{i_0-1}c_i\cdot \left\{\mathfrak d <2^{i}\right\}\right)+\left\{\mathfrak d <2^{j_0}\right\}\supseteq\left(\sum_{i=j_0}^{i_0-1}c_i\cdot \left\{\mathfrak d <2^{i}\right\}\right)+ S_q.
\end{equation*}
Hence, 
\begin{equation*}
\begin{split}
S_{p+q}&\supseteq\left(\sum_{i=-n_p}^{j_0-1}c_i\cdot  \left(\left\{\mathfrak d <2^{i}\right\}\cap B_{2^i}(0)\right)\right)+ \left(\sum_{i=j_0}^{i_0-1}c_i\cdot \left(\left\{\mathfrak d <2^{i}\right\}\cap B_{2^i}(0)\right)\right)\\
&\qquad\qquad\qquad + S_q+\left(\sum_{i=i_0+1}^{n_p}c_i\cdot   \left(\left\{\mathfrak d <2^{i}\right\}\cap B_{2^i}(0)\right)\right),
\end{split}
\end{equation*} 
and it yields \eqref{Equa:rela-S-q-p}. 
\end{proof}
\quad\\
As the consequence, for any $p,q\in B$ with $q<p$, it holds  
\begin{equation*}
B^d_{\delta_0}(0)+S_q\subset S_p \subseteq~B^d_{p}(0)\quad\mathrm{for~some~}\delta_0>0.
\end{equation*}
We can extend the definition of $S_q$ to $\R$ by setting
\begin{equation*}
S_r:= \bigcup_{B\ni q\leq r} S_q\qquad\forall r>0.
\end{equation*}
Being the limit of an increasing sequence of sets, $S_r$ are symmetric, convex,  open sublevel set containing $0$, and  $\displaystyle \bigcup_{r\in\R} S_r=\R^d$. Moreover, for every $r<r'$, there exists $\delta>0$ such that 
\begin{equation*}
 B^d_{\delta}+S_r\subseteq S_{r'}\subseteq B^{d}_{r'}(0).
\end{equation*}
Hence the function $\tilde{\mathfrak d}:\R^d\to [0, +\infty)$ defined as 
\begin{equation}
\label{Equa:!d}
\widetilde{\mathfrak d}(w) :=\inf\{r>0:w\in S_r\},
\end{equation}
is continuous and satisfies 
\[
\{\widetilde{\mathfrak d}<r\}=\bigcup_{\substack{q\in\mathcal B\\q<r}}S_q.
\]
Moreover, the convexity of $0\in S_r$ implies that the map $t\mapsto \tilde{\mathfrak d}(tw)$ is nondecreasing in $[0,+\infty)$ for all $w\in \R^d$. 
Since $\{\tilde{\mathfrak d} < h\}$ is a symmetric convex open set containing $0$,  the minimal diameter of $\{\tilde{\mathfrak d} < h\}$ is defined as follows.
\begin{definition}
\label{Def:phi_function_shape}
For all $h \geq 0$, we define  
\begin{equation}
\label{Equa:phi(h)}
\phi(h) = \min \{ |w|: \tilde{\mathfrak d}(w) = h \}=\sup\left\{r>0:B^d_r(0)\subseteq \{\tilde{\mathfrak d} < h\}\right\}.
\end{equation}
\end{definition}

\begin{proposition}
\label{Prop:frak_d_distace}
Assume that $L$ is strictly convex. Then the function $\tilde{\mathfrak d}$ defined in (\ref{Equa:!d}) is a distance. Moreover, 
\begin{enumerate}
\item  \label{Point_1-Lip} For every $i\leq 0$, the function ${\bf d}$ is  $2^{(-i+1)}$-$\tilde{\mathfrak d}$-Lipschitz in $\mathcal{Q}_{i}$;
\item   \label{Point_2-Lset}The function $\phi(h)$ is positive for $h>0$, strictly increasing, bounded by $h$ and superadditive.
\end{enumerate}
\end{proposition}


\begin{proof} 
The symmetry of $\tilde{\mathfrak d}$ is obvious, being the sublevel sets convex and symmetric. The triangle inequality of $\tilde{\mathfrak d}$, i.e., 
\begin{equation*}
\tilde{\mathfrak d}(x_1)+\tilde{\mathfrak  d}(x_2)\geq\tilde{\mathfrak d}(x_1+x_2)\qquad\forall x_1,x_2\in\R^d,
\end{equation*}
is given by
\begin{eqnarray*}
S_{r_1}+S_{r_2}&=&\left(\bigcup_{B\ni q\leq r_1}S_q\right)+\left(\bigcup_{B\ni p\leq r_2}S_p\right)~=~\bigcup_{B\ni q\leq r_1}\left(S_q+\left(\bigcup_{B\ni p\leq r_2}S_p\right)\right)\cr\cr
&=&\bigcup_{B\ni q\leq r_1}\left(\bigcup_{B\ni p\leq r_2}(S_q+S_p )\right)\subseteq\bigcup_{B\ni q\leq r_1}\bigcup_{B\ni p\leq r_2}S_{p+q}
=~S_{r_1+r_2}\qquad\forall r_1,r_2\geq 0.
\end{eqnarray*}
For any $w\in\R^d$, let  $i_0\in \Z$ be such that $w\in S_{2^{i_0+1}}\backslash S_{2^{i_0}}$. By the continuity of $\mathfrak d$, there exists  $\bar{t}\in [0,1]$ such that  $\bar{t}w\in\partial S_{2^{i_0}}$ and it yields 
\begin{equation*}
\tilde{\mathfrak d}(w)~\geq~\tilde{\mathfrak d}(\bar{t}w)~=~2^{i_0}~\geq~{\mathfrak d(w)\over 2}.
\end{equation*}
From Lemma \ref{Lem:lipschitz_Q_i}, for all $i\leq 0$, it holds
\begin{equation*}
|{\bf d}(x)-{\bf d}(x')|~\leq~ 2^{-i}\cdot\mathfrak d(x-x')~\leq~2^{-i+1}\cdot\tilde{\mathfrak d}(x-x')\qquad\forall x,x'\in\mathcal{Q}_i,
\end{equation*}
which yields Point \ref{Point_1-Lip}.

Next, by (\ref{Equa:phi(h)}), the function $\phi$ is clearly positive for $h > 0$, and since $\{\tilde{\mathfrak d} < h\}$ is strictly increasing, so it is $\phi(h)$. From $\{\tilde{\mathfrak d} < h\} \subset B^d_h(0)$ it follows that $\phi(h) \leq h$. 
Finally, for every $0\leq h_1,h_2<\infty$, it holds
\begin{equation*}
B^d_{\phi(h_1)+\phi(h_2)}(0) = B^d_{\phi(h_1)}(0) + B^d_{\phi(h_2)}(0) \subset \{\tilde{\mathfrak d} < h_1\} + \{\tilde{\mathfrak d} < h_2\} \subset \{\tilde{\mathfrak d} < h_1 + h_2\},
\end{equation*}
which means $\phi(h_1) + \phi(h_2) \leq \phi(h_1 + h_2)$. Hence, Point \ref{Point_2-Lset} holds.

\end{proof} 

\section{Compactness estimates in $W^{1,1}(\R^d)$ for solutions}
\label{S:compact_L1_rays}
In this section, we quantify the compactness of the set of solutions to the Hamilton–Jacobi equation (\ref{Equa:HJ_equation_0}) at time $t=1$ using the concept of metric entropy (or $\varepsilon$-entropy) defined in (\ref{Komo}). More precisely, for a fixed  $R_0,M>0$, consider the set of Lipschitz initial data  with compact support
\begin{equation*}
\mathcal{U}^0_{[R_0,M]}:=\{v:\R^d\to\R:\mathrm{supp}(v)\subseteq B^{d}_{R_0}(0), |v(x)-v(y)|\leq M |x-y|\},\qquad 
\end{equation*}
we denote by 
\begin{equation*}
\mathcal{U}^{1}_{[R_0,M]}:=\left\{u(1,\cdot): u~\mathrm{solves}~(\ref{Equa:HJ_equation_0})~\mathrm{with}~u_0\in\mathcal{U}^0_{[R_0,M]}\right\},\qquad \nabla\mathcal{U}^{1}_{[R_0,M]}:=\left\{\nabla u_1: u_1\in \mathcal{U}^{1}_{[R_0,M]} \right\},
\end{equation*}
and 
\begin{equation*}
\mathcal{D}_{[R_0,M]}:=\left\{{\bf d}=DH(Du(1,\cdot)): u(1,\cdot)\in \mathcal{U}^{1}_{[R_0,M]} \right\}.
\end{equation*}
Notice that 
\begin{equation*}
\mathcal{U}^{1}_{[R_0,M]}\subseteq W^{1,1}_0(\R^d).
\end{equation*}
For every $\ve>0$, we establish an upper bound on $\mathcal{H}_{\ve}\big(\mathcal{U}^{1}_{[R_0,M]}\big |W^{1,1}(\R^d)\big)$ by two methods. In the first,  we approximate ${\bf d}\in \mathcal{D}_{[R_0,M]}$ with a BV function up to an $L^1$-distance of $\ve$, and then we estimate the $\ve$-entropy of this set of BV functions. In the second, we estimate directly the $\ve$-entropy of the set of solutions by relying on their $\tilde{\mathfrak d}$-Lipschitz properties.

\subsection{BV approximating functions.} Assume that $u_0\in\mathcal{U}^{0}_{[R_0,M]}$.  Since the speed of optimal rays is bounded by $\Lambda$ defined in (2.3), it holds
\begin{equation*}
\supp({\bf d})\subseteq B^d_{R_0+\Lambda}(0).
\end{equation*}
%
\begin{proposition}\label{BV-app} For any $\varepsilon>0$ sufficiently small, there exists a piecewise constant function ${\bf d}_{\varepsilon}:\R^d\to\R^d$ such that 
\begin{equation*}
\|{\bf d}-{\bf d}_{\varepsilon}\|_{{\bf L}^1(\R^d)}\leq\varepsilon\qquad\mathrm{and}\qquad  \TV({\bf d}_{\varepsilon})\leq{\kappa_dC_1\over 8\Lambda C_{2}}\cdot \frac{(1+\log_2(4\Lambda C_2/\ve))\cdot \varepsilon^2}{\phi\big(\ve^2/\big(32C_dC^2_{2}\Lambda\big)\big)}
\end{equation*}
where $\kappa_d$ is the Besicovitch constant, and 
\begin{equation}
\label{Cons:C2}
C_d:=6\sqrt d,\qquad C_1:= {\mathcal{H}^{d-1}\left(\partial B^{d}_{1}(0)\right)\over \mathcal{L}^d(B^d_1(0))},\qquad C_{2}:={d(R_0+3\Lambda)\over R_0+2\Lambda}\mathcal{L}^d\left(B^d_{R_0+2\Lambda}(0)\right)
\end{equation}
\end{proposition}
\begin{proof}
Recall that $\mathcal{Q}_{-i}$ is the set of point $x$ such that  the final time of the optimal ray passing through $x$ at time $1$ is not smaller than  $1 + 2^{-i}$. Observe that  outside the ball of radius $R_1:=R_0+2\Lambda$  all optimal rays are constant and they exists up to time $t=2$, we have
\begin{equation*}
\R^d\backslash B_{R_1}^d(0)\subseteq\mathcal{Q}_{-i}\qquad\forall i\geq 1.
\end{equation*}
{\bf 1.} From Proposition \ref{Prop:frak_d_distace}, by applying the McShane extension theorem \cite{McShane} componentwise and then composing with the orthogonal projection onto $\overline B^d_\Lambda(0)$, we obtain a $2^{i+1}\sqrt d$-$\tilde{\mathfrak d}$-Lipschitz extension ${\bf d}_i$ of ${\bf d}|_{\mathcal Q_{-i}}$ satisfying
\[
\|{\bf d}_i\|_\infty\leq\Lambda,\qquad {\bf d}_i(x)=0\quad\forall x\notin B^d_{R_1}(0).
\]
For $I\geq 1$ fixed, we write 
\begin{equation*}
{\bf d}_{I}~=~\sum_{j=0}^{I-1}~{\bfg}_{j}\qquad\mathrm{with}\qquad \bfg_0~=~{\bf d}_1,\qquad \bfg_j={\bf d}_{j+1}-{\bf d}_j\qquad\forall j\geq 1.
\end{equation*}
Here the function $\bfg_{j}:\R^d\to\R^d$ is $C_d2^j$-$\tilde{\mathfrak d}$-Lipschitz  and 
\begin{equation*}
\bfg_j(x)~=~0\qquad\forall x\in \mathcal{Q}_{-j},\ j\geq 1.
\end{equation*}
Set $\Omega_j:=\{x:\bfg_j(x)\neq0\}$. From Lemma \ref{Lem:Qi-area} and (\ref{Cons:C2}), it holds 
\begin{equation*}
\begin{split}
\mathcal{L}^d\left(\Omega_j\right) &\leq \mathcal{L}^d\left(\mathcal{Q}^c_{-j}\bigcap B^d_{R_1}(0)\right)~=~\mathcal{L}^d\left(B^d_{R_1}(0)\right)-\mathcal{L}^d\left(\mathcal{Q}_{-j}\bigcap B^d_{R_1}(0)\right) \\
&\leq \mathcal{L}^d\left(B^d_{R_1}(0)\right)- \big( 1 + 2^{-j} \big)^{-d} \mathcal{L}^d\left( B^d_{R_1-\Lambda 2^{-j}}(0)\right) \\
&\leq \left(1-\left(R_1-\Lambda 2^{-j}\over R_1(1+2^{-j})\right)^d\right)\cdot \mathcal{L}^d\left(B^d_{R_1}(0)\right) \\
&\leq {d(R_1+\Lambda)\over R_1}\cdot 2^{-j}\cdot \mathcal{L}^d\left(B^d_{R_1}(0)\right)=C_22^{-j}
\end{split}
\end{equation*}
for all $j\geq 1$. For $j=0$, the bound follows from $\mathcal L^d(\Omega_0)\leq\mathcal L^d(B^d_{R_1}(0))\leq C_2$.
\quad\\
\quad\\
{\bf 2.} Given any $h>0$ sufficiently small, we construct an $L^1$-approximation function of $\bfg_j$ having a bounded total variation for every $j\geq 0$.
Let $I_{j,h}$ be the set of point $x\in \Omega_j$ such that 
\begin{equation*}
x+B^{d}_{\phi(h)}(0)\subseteq\Omega_j,
\end{equation*}
where $\phi(h)$ is the minimal diameter of $\{\tilde{\mathfrak d} < h\}$, as defined in  (\ref{Equa:phi(h)}). We denote by 
\begin{equation*}
A_{j,h}~=~\bigcup_{x\in I_{j,h}}~\left(x+B^{d}_{\phi(h)}(0)\right)\subseteq\Omega_j.
\end{equation*}
By the Besicovitch covering lemma (see, e.g., \cite{Fed}), there exists a subset $J_{j,h}$ of $I_{j,h}$  such that 
\[
\begin{cases}
I_{j,h}\subseteq \tilde A_{j,h} := \bigcup_{x\in J_{j,h}}~(x+B^d_{\phi(h)}(0)) \subset A_{j,h} \subset \bigcup_{x\in J_{j,h}}~(x+B^d_{2\phi(h)}(0)),\\[2mm]
\#\big\{x\in J_{j,h}:z\in x+B^d_{\phi(h)}(0)\big\}\leq\kappa_d\qquad\forall z\in A_{j,h}.
\end{cases}
\]
Thus, one has that 
\begin{equation*}
\begin{split}
\#(J_{j,h})\cdot Vol \left(B^{d}_{\phi(h)}(0)\right) &= \int_{\R^d}\sum_{x\in J_{j,h}}\chi_{x+B^{d}_{\phi(h)}(0)}(z) \, \mathcal{L}^d(dz) \\
&= \int_{\R^d}\#\left\{x\in J_{j,h}:z\in \chi_{x+B^{d}_{\phi(h)}(0)}\right\}\mathcal{L}^d(dz) \leq \kappa_d \mathcal L^d(\tilde A_{j,h})\\ &\leq \kappa_d\cdot \mathcal{L}^d(A_{j,h})\leq\kappa_d\cdot \mathcal{L}^d(\Omega_j),
\end{split}
\end{equation*}
and it yields
\begin{equation*}
\#(J_{j,h})~\leq~\kappa_d\cdot {\mathcal{L}^d(\Omega_j)\over Vol \left(B^{d}_{\phi(h)}(0)\right)}\leq {\kappa_dC_{2} 2^{-j}\over  \mathcal{L}^d\left(B^{d}_{\phi(h)}(0)\right)}.
\end{equation*}
Write  $J_{j,h}=\{z_1,z_2,\dots, z_{\#(J_{j,h})}\}$, and  divide the set $\tilde A_{j,h}$ into $\#(J_{j,h})$ subsets by induction
\begin{equation*}
\tilde A_{z_1}:=z_1+B^{d}_{\phi(h)}(0)\qquad\mathrm{and}\qquad \tilde A_{z_{n+1}}:=\left(z_{n+1}+B^{d}_{\phi(h)}(0)\right)\backslash \bigcup_{i=1}^n \tilde A_{z_i},
\end{equation*}
we get 
\begin{equation*}
\begin{split}
\mathcal{H}^{d-1}\left(\bigcup_i\partial(z_i+B^d_{\phi(h)}(0))\right)&\leq\#(J_{j,h})\cdot \mathcal{H}^{d-1}\left(\partial B^{d}_{\phi(h)}(0)\right)\leq{ \kappa_d C_22^{-j}\mathcal{H}^{d-1}\left(\partial B^{d}_{\phi(h)}(0)\right)\over  \mathcal{L}^d\big(B^d_{\phi(h)}(0)\big) }={\kappa_dC_1C_{2} 2^{-j}\over  \phi(h)}.
\end{split}
\end{equation*}
The approximating function $\tilde{\bfg}_{j,h}:\R^d\to\R^d$ is defined as
\begin{equation*}
\tilde{\bfg}_{j,h}(x)~=~\begin{cases} 0 & \forall x\in \R^d\backslash \tilde{A}_{j,h}, \\
\bfg_j(z_i) & x\in \tilde{A}_{z_i}.
\end{cases}
\end{equation*}
The following estimates hold:
\begin{enumerate}
\item every point $x \in \R^d$ is contained in $\tilde A_{j,h}$, or its distance from the complement of $\Omega_j$ is less than $\phi(h)$, so that from the  $C_d2^j$-$\tilde{\mathfrak d}$-Lipschitz regularity of $\bfg_j$,
\begin{equation*}
\big\| \tilde{\bfg}_{j,h} - \bfg_j \big\|_{{\bf L}^1(\R^d)}~\leq~C_d2^jh\cdot \mathcal{L}^d(\Omega_j)\leq C_dC_{2}h;
\end{equation*}
\item Notice that for every $z_i\neq z_k$ with $z_i+B^d_{\phi(h)}\cap z_k+B^d_{\phi(h)}\neq \emptyset $, one has
\begin{equation*}
|\bfg_j(z_i) -\bfg_j(z_k)|\leq C_d2^j\tilde{\mathfrak d}(z_i-z_k)\leq C_d2^{j+1} \tilde{\mathfrak{d}}([z_i-z_k]/2)\leq C_d2^{j+1}h.
\end{equation*}
At an interface with the zero region, the jump is also bounded by $C_d2^{j+1}h$, since $I_{j,h}\subseteq\tilde A_{j,h}$. The total variation of $\tilde{\bfg}_{j,h}$ can be estimated by
\begin{equation*}
\TV(\tilde{\bfg}_{j,h})~\leq~C_d2^{j+1}h\cdot \mathcal{H}^{d-1}\left(\bigcup_i\partial(z_i+B^d_{\phi(h)}(0))\right)\leq 2C_d\kappa_dC_1C_{2} \cdot {h\over \phi (h)}.
\end{equation*}
\end{enumerate}

\noindent {\bf 3.} The piecewise constant approximation of ${\bf d}_{I}$ is defined by 
\begin{equation*}
\tilde{{\bf d}}_I=\sum_{j=0}^{I-1}\tilde{\bfg}_{j,h_j}\qquad\mathrm{with}\qquad h_j=2^{-j}h.
\end{equation*}
A direct computation yields:
\begin{enumerate}
\item estimate of total variation,
\begin{equation*}
\begin{split}
\TV(\tilde{\bfd}_I) &\leq   \sum_{j=0}^{I-1}\TV\big(\tilde{\bfg}_{j,h_j}\big)\leq  2C_d\kappa_dC_1C_2 \cdot \sum_{j=0}^{I-1} \frac{2^{-j} h}{\phi\left(2^{-j}h\right)} \\
\text{superadditivity of $\phi$} \ &\leq 2C_d\kappa_dC_1C_2 \cdot \sum_{j=0}^{I-1} \frac{2^{-j} h}{2^{I-j}\cdot\phi\left(2^{-I} h\right)}= 2C_d\kappa_dC_1C_2  \cdot \frac{I\cdot 2^{-I} h}{\phi(2^{-I} h)}.
\end{split}
\end{equation*}
\item estimate of the $L^1$-distance,
\begin{equation*}
\begin{split}
\big\| {\bfd} - \tilde{{\bfd}}_{I} \big\|_{L^1(\R^d)}
&\leq \|{\bf d}-{\bf d}_I\|_{L^1(\R^d)}+\sum_{j=0}^{I-1}\|\tilde{\bfg}_{j,h_j}-{\bf g}_j\|_{L^1(\R^d)}\\
&\leq 2\Lambda C_2 2^{-I}+C_d C_2\sum_{j=0}^{I-1}2^{-j}h
\leq C_2(2\Lambda 2^{-I}+2C_dh).
\end{split}
\end{equation*}
\end{enumerate}
Thus, for $\varepsilon>0$, we choose 
\begin{equation*}
h~=~{\varepsilon\over 4C_d C_{2}},\qquad  I~=~\left\lfloor \log_2\left(4\Lambda C_{2}\over \epsilon\right)\right\rfloor+1,
\end{equation*}
and define
\begin{equation*}
{\bf d}_{\varepsilon}~=~\tilde{{\bf d}}_{I},
\end{equation*}
where $\lfloor \cdot \rfloor$ is the integer part. With these choices we finally deduce that
\[
\|{\bf d}-{\bf d}_{\varepsilon}\|_{L^1(\R^d)}\leq\varepsilon\qquad\mathrm{and}\qquad  \TV({\bf d}_{\varepsilon})\leq{\kappa_dC_1\over 8\Lambda C_{2}}\cdot \frac{(1+\log_2(4\Lambda C_2/\ve))\cdot \varepsilon^2}{\phi\big(\ve^2/\big(32C_dC^2_{2}\Lambda\big)\big)},
\]
and the proof is complete.
\end{proof}

As a consequence of the covering estimates for BV functions (see e.g. in \cite{DN}), we obtain
\begin{corollary}
\label{coro:final_cover_case_1}
For any $\varepsilon>0$ sufficiently small, it holds
\begin{equation*}
\mathcal{H}_{\ve}\big(\mathcal{D}_{[R_0,M]}\big |L^1(\R^d)\big)\leq C_3\cdot \left({\log_2({1/\ve})\ve\over \phi\big(\ve^2/\big(32C_dC^2_{2}\Lambda\big)\big)}\right)^d,
\end{equation*}
for some constant $C_3>0$ depending only on $R_0,\Lambda$ and $d$.
\end{corollary}
Toward an estimate on the $\ve$-entropy of the set of solutions $\mathcal{U}^{1}_{[R_0,M]}$ in $W^{1,1}(\R^d)$, we introduce  the strictly increasing function  $\Psi: [0,2M]\to [0,\infty)$ defined by 
\begin{equation*}
\Psi_M(s):=s\cdot \min_{p,q\in \overline{B}^d_M(0), |p-q|\geq s} {|DH(p)-DH(q)|\over |p-q|},\qquad s\in (0,2M],\qquad \Psi_M(0)=0.
\end{equation*}
Observe that the map $s\mapsto {\Psi_M(s)\over s}$ is increasing and satisfies 
\begin{equation*}
\Psi_M(|p-q|)\leq |DH(p)-DH(q)|,\qquad p,q\in\overline{B}(0,M).
\end{equation*}
\begin{proposition}
\label{Prop:final_cover_case_1} For any $\varepsilon>0$ sufficiently small, it holds
\begin{equation*}
\mathcal{H}_{\ve}\big(\mathcal{U}^{1}_{[R_0,M]}\big |W_0^{1,1}(\R^d)\big)\leq C_4\cdot \left({\log_2({1/\Psi_M(\ve/C_4)})\Psi_M(\ve/C_4)\over \phi\big(\Psi_M^2(\ve/C_4)/\big(32C_dC^2_{2}\Lambda\big)\big)}\right)^d,
\end{equation*}
for some constant $C_4>0$ depending only on $R_0,\Lambda$ and $d$.
\end{proposition}
\begin{proof} {\bf 1}. For every $u_1,u_2\in \mathcal{U}^{1}_{[R_0,M]}$, it holds
\begin{equation*}
{\bf d}_i(x)=DH(Du_i(x))\in\mathcal{D}_{[R_0,M]},\qquad i=1,2.
\end{equation*}
For a.e. $x\in \R^d$ such that 
\begin{equation*}
|Du_1(x)-Du_2(x)|\geq  \Psi_M^{-1}\left(\|{\bf d}_2-{\bf d}_1\|_{L^1(\R^d)}\right),
\end{equation*}
we have  
\begin{equation*}
\begin{split}
|Du_1(x)-Du_2(x)|&\leq {|Du_1(x)-Du_2(x)|\over \Psi_M(|Du_1(x)-Du_2(x)|)}\cdot |{\bf d}_1(x)-{\bf d}_2(x)|\\[2mm]
&\leq  \Psi_M^{-1}\left(\|{\bf d}_2-{\bf d}_1\|_{L^1(\R^d)}\right)\cdot {|{\bf d}_1(x)-{\bf d}_2(x)|\over \|{\bf d}_2-{\bf d}_1\|_{L^1(\R^d)} }.
\end{split}
\end{equation*}
Hence, we get 
\begin{equation*}
\begin{split}
\|Du_1-Du_2\|_{L^1(\R^d)}&\leq \int_{B_{R_0+\Lambda}^d(0)}\Psi_M^{-1}\left(\|{\bf d}_2-{\bf d}_1\|_{L^1(\R^d)}\right)\cdot \left(1+{|{\bf d}_1(x)-{\bf d}_2(x)|\over \|{\bf d}_2-{\bf d}_1\|_{L^1(\R^d)} }\right)dx\\
&\leq \big(1+\mathcal L^d(B^d_{R_0+\Lambda}(0))\big)\cdot \Psi_M^{-1}\left(\|{\bf d}_2-{\bf d}_1\|_{L^1(\R^d)}\right)
\end{split}
\end{equation*}
{\bf 2.} Notice that 
\begin{equation*}
u_1(x)=u_2(x)=0\qquad\forall x\in \R^d\backslash B^d_{R_0+\Lambda}(0).
\end{equation*}
By the Poincar\'e inequality \cite{AD}, we derive 
\begin{equation*}
\begin{split}
\|u_2-u_1\|_{L^1(\R^d)}&=\|u_2-u_1\|_{L^1(B^d_{R_0+\Lambda})(0)}\\[2mm]
&\leq \big[\mathcal{L}^d(B_{R_0+\Lambda})\big]^{1/d}\cdot  \|Du_1-Du_2\|_{L^1(B_{R_0+\Lambda})}\\[2mm]
&\leq \big(1+\mathcal L^d(B^d_{R_0+\Lambda}(0))\big)\big[\mathcal{L}^d(B_{R_0+\Lambda})\big]^{1/d}\cdot \Psi_M^{-1}\left(\|{\bf d}_2-{\bf d}_1\|_{L^1(\R^d)}\right),
\end{split}
\end{equation*}
which yields 
\begin{equation*}
\|u_2-u_1\|_{W^{1,1}(\R^d)}\leq\big(1+\mathcal L^d(B^d_{R_0+\Lambda}(0))\big)\left(\big[\mathcal{L}^d(B_{R_0+\Lambda})\big]^{1/d}+1\right)\cdot \Psi_M^{-1}\left(\|{\bf d}_2-{\bf d}_1\|_{L^1(\R^d)}\right).
\end{equation*}
Finally, by Corollary \ref{coro:final_cover_case_1}, we obtain that 
\begin{equation*}
\mathcal{H}_{\ve}\big(\mathcal{U}^{1}_{[R_0,M]}\big |W_0^{1,1}(\R^d)\big)\leq C_4\cdot \left({\log_2({1/\Psi_M(\ve/C_4)})\Psi_M(\ve/C_4)\over \phi\big(\Psi_M^2(\ve/C_4)/\big(32C_dC^2_{2}\Lambda\big)\big)}\right)^d,
\end{equation*}
and the proof is complete. 
\end{proof}

In general, the bound in Proposition \ref{Prop:final_cover_case_1} is not optimal. In the following subsections, we establish the $\varepsilon$-entropy of the class of $\gamma$-$\tilde{\mathfrak d}$-Lipschitz functions with compact support in $L^1(\mathbb{R}^d)$, and use this result to derive sharper estimates for $\mathcal{H}_{\varepsilon}\left(\mathcal{D}_{[R_0,M]} \big| L^1(\mathbb{R}^d)\right)$ and $\mathcal{H}_{\varepsilon}\left(\mathcal{U}^{1}_{[R_0,M]} \big| W^{1,1}_0(\mathbb{R}^d)\right)$.

\subsection{Compactness estimates in $L^{1}$ for $\tilde{\mathfrak d}$-Lipschitz functions}
\label{Ss:direct_cover_holder}
Given constant $\gamma, K, R_1>0$, let us provide an upper estimate on the $\ve$-entropy in $ L^{1}(\R)^d$ for the following class of $\gamma$\comme{-}$\tilde{\mathfrak d}$-Lipschitz functions with compact support:
\begin{equation}\label{eqn:F}
\mathcal{F}^{\gamma}_{[R_1,K]} := \Big\{ \bfg: \R^d \to \R^d\  \text{is $\gamma$-$\tilde{\mathfrak d}$-Lipschitz and $\{\bfg\neq0\} \subset (-R_1,R_1)^d$ with $\mathcal{L}^d(\{\bfg\neq0\}) \leq K$} \Big\}.
\end{equation}

\begin{lemma}\label{Lem:Co-F} For every $\varepsilon>0$ sufficiently small, it holds 
\begin{equation}\label{co-F}
\mathcal{H}_{\varepsilon}\left(\mathcal{F}^{\gamma}_{[R_1,K]}\Big| L^1(\R^d)\right)\leq C(1+|\log_2(R_1)|+|\log_2(1/K)|)\cdot {K\over \mathcal{L}^d\left(\left\{\tilde{\mathfrak d}<{\varepsilon\over 2\gamma d^{3/2} K}\right\}\right)}.
\end{equation}
\end{lemma}
\begin{proof} For every $h>0$, since the sublevel set $\{\tilde{\mathfrak d}<h\}$ is  convex and symmetric, there exists a closed $d$-orthotope $P_h$ such that 
\begin{equation}\label{eqn:In-Ph}
\{\tilde{\mathfrak d}<h\}\subseteq P_h \subseteq\overline{\sum_{i=1}^{d}\{\tilde{\mathfrak d}<h\}}.
\end{equation}
In an orthonormal coordinate system, we can write
\begin{equation*}
P_h=[-h_1,h_1]\times [-h_2,h_2]\times\dots \times [-h_d,h_d].
\end{equation*}
In these coordinates, the nonzero set of ${\bf g}$ is contained in $(-R_*,R_*)^d$, where $R_*:=\sqrt{d}R_1$. Let us cover this cube by a rectangular grid of translates of $P_h$ with pairwise disjoint interiors,
\begin{equation*}
(-R_*,R_*)^d\subseteq\bigcup_{i=1}^{N_h} \big( z_i + P_h \big),\qquad N_h=\prod_{i=1}^d \left\lceil {R_*\over h_i}\right\rceil\leq{(4R_*)^d\over |P_h|},
\end{equation*}
where the last inequality holds for $h>0$ sufficiently small. Ordering the orthotopes along a path through the grid, we can require that $(-R_*,\dots,-R_*)\in z_{1}+P_h$ and that consecutive orthotopes share a face. In particular,
\begin{equation*}
(z_{i}+P_h)\cap(z_{i+1}+P_h)\neq\emptyset \qquad\forall i\in \{1,2,\dots, N_h-1\}.
\end{equation*}
Given any $\bfg=(g_1,g_2,\dots, g_d) \in \mathcal{F}^{\gamma}_{[R_1,K]}$, we define an approximation $\tilde{\bfg}=(\tilde{g}_1,\tilde{g}_2,\dots,\tilde{g}_d)$ of ${\bfg}$    as follows: for every $j\in \{1,\cdots, d\}$, if 
\begin{equation*}
x \in (z_i+P_h) \setminus \bigcup_{1\leq k < i} (z_k+ P_h), 
\end{equation*}
then 
\begin{equation*}
\tilde{g}_j(x)~=~\begin{cases}
0 & (z_i+P_h) \not\subset \{\bfg\neq0\}, \\[2mm]
\gamma dh\cdot \left\lfloor \frac{g_{j}(z_i)}{\gamma dh} \right\rfloor & z_i+P_h\subseteq \{\bfg\neq0\}.
\end{cases}
\end{equation*}
We set $\tilde{\bfg}=0$ outside the union of the orthotopes. By the $\gamma$-$\tilde{\mathfrak d}$-Lipschitz regularity of ${\bf g}$ and $\{\bfg\neq0\} \subset (-R_1,R_1)^d$, the piecewise constant functions $\tilde{g}_j$ take values in $dh\gamma\cdot\Z$ and satisfy
\begin{equation*}
\tilde{g}_{j}(z_1)~=~0,\qquad |\tilde{g}_j(z_{i+1})-\tilde{g}_j(z_{i})|~\in~\{0,\gamma dh,2\gamma dh,3\gamma dh\}\qquad\forall i\in\{1,2,\dots, N_h-1\},
\end{equation*}
and 
\begin{equation*}
\{\tilde{\bfg}\neq0\}\subseteq\{\bfg\neq0\},\qquad \big\| \tilde{g}_j - g_j \big\|_{L^{\infty}(\R^d)}~\leq~2\gamma dh.
\end{equation*}
Hence, by integrating we have 
\begin{equation}\label{Equa:Count1}
\big\| \tilde{\bfg} - \bfg \big\|_{L^1(\R^d)} \leq 2 \gamma d^{3/2} h \cdot \mathcal{L}^d\left(\{\bfg\neq0\} \right) \leq 2 \gamma d^{3/2}K\cdot h.
\end{equation}
On the other hand, since $\mathcal{L}^d(\{\bfg\neq0\}) \leq K$, it holds
\begin{equation*}
\sharp\left\{i\in \{1,2,\dots, N_h\}:\tilde{g}_{j}(z_i)\neq0\right\}\leq{K\over |P_h|}.
\end{equation*}
To estimate the number of possible choices, set
\begin{equation*}
K_*:=\min\{K,(4R_*)^d\},\qquad
m_h:=\min\left\{N_h,\left\lfloor{K_*\over |P_h|}\right\rfloor\right\}.
\end{equation*}
For each choice of $k$ nonzero positions, there are at most $7^k$ possible configurations: at each nonzero position there are at most $7$ choices given the value at the preceding position, while at all other positions the value is prescribed to be zero. Hence, for $m_h\geq1$, we obtain
\begin{equation*}
\begin{split}
\sharp \big\{\tilde{g}_j:{\bf g}\in\mathcal{F}^{\gamma}_{[R_1,K]}\big\}
&\leq\sum_{k=0}^{m_h}{N_h\choose k}7^k
\leq\left({7eN_h\over m_h}\right)^{m_h}\leq\left({7e(4R_*)^d\over K_*}\right)^{K_*/|P_h|},
\end{split}
\end{equation*}
where the last inequality follows from the monotonicity of $s\mapsto (a/s)^s$ on $(0,a/e]$, with $a=7e(4R_*)^d/|P_h|$. If $m_h=0$, there is only one possible configuration. This implies that
\begin{equation*}
\sharp \left\{ \tilde{\bfg}:\bfg \in \mathcal{F}^{\gamma}_{[R_1,K]} \right\}~\leq~ \left({7e(4R_*)^d\over K_*}\right)^{dK_*/|P_h|}.
\end{equation*}
In particular, for every $\varepsilon>0$, choosing $h={\varepsilon\over 2\gamma d^{3/2}\cdot K}$, we obtain 
\begin{equation*}
\mathcal{H}_{\varepsilon}\left(\mathcal{F}^{\gamma}_{[R_1,K]}\Big|  L^1(\R^d)\right)\leq C(1+|\log_2(R_1)|+|\log_2(1/K)|)\cdot {dK\over |P_h|},
\end{equation*}
and (\ref{eqn:In-Ph}) yields (\ref{co-F}).
\end{proof}
Using this lemma, we  improve  an upper estimate of the $\ve$-entropy for the set $\mathcal{D}_{[R_0,M]}$ in $L^1(\R^d)$ which is obtained in Corollary \ref{coro:final_cover_case_1}.

\begin{theorem}
\label{Theo:comapct_estim_1}
For every $\ve>0$ sufficiently small, it holds 
\begin{equation*}
\mathcal{H}_{\ve}\left(\mathcal{D}_{[R_0,M]}\big|L^1(\R^d)\right)\leq  {CC_3\over \mathcal{L}^d\left(\left\{\tilde{\mathfrak d}<{\varepsilon\over 8C_d d^{3/2} C_2\log_2(1/\ve)}\right\}\right)},
\end{equation*}
with $C_3:=C_2(4+2|\log_2 R_1|+2|\log_2 C_2|\big)$.
\end{theorem}

\begin{proof}
As in the proof of Proposition \ref{BV-app}, for every $I\geq 1$ we approximate ${\bf d}\in \mathcal{D}_{[R_0,M]}$ by 
\begin{equation}\label{eqn:app-d}
{\bf d}_{I}=\sum_{j=0}^{I-1}\bfg_{j}\qquad\mathrm{with}\qquad \|{\bf d}-{\bf d}_I\|_{L^1(\R^d)}\leq 2\Lambda C_2 2^{-I},
\end{equation}
where  $\bfg_{j}:\R^d\to\R^d$ is $C_d2^j$-$\tilde{\mathfrak d}$-Lipschitz  and 
\begin{equation*}
\Omega_j \subset (-R_1,R_1)^d,\qquad \mathcal{L}^d\left(\Omega_j\right)\leq C_22^{-j},\qquad \ j\geq 0.
\end{equation*}
For every $j\in \{0,1,\dots, I-1\}$, we denote by $\mathcal G^{j}_{[R_0,M]}$ as the set of $\bfg_j$ functions for every $\bfd \in \mathcal D_{[R_0,M]}$, and $\mathcal D^{I}_{[R_0,M]}$ as the set of the approximating vectors $\bfd_I$:
$$
\mathcal G^{j}_{[R_0,M]}=\big\{ {\bf g}_j:{\bf d}\in\mathcal{D}_{[R_0,M]} \big\} \qquad \mathrm{and} \qquad \mathcal{D}^I_{[R_0,M]}~=~\big\{{\bf d}_I:{\bf d}\in\mathcal{D}_{[R_0,M]} \big\}.
$$
From (\ref{eqn:F}), it holds
\[
\mathcal G^{j}_{[R_0,M]}\subseteq \mathcal{F}^{C_d2^j}_{[R_1, C_22^{-j}]}\qquad\forall j\in  \{0,1,\dots, I-1\}.
\]
Hence, for every $\ve'>0$ sufficiently small, we use the above lemma to obtain the estimate
\begin{equation*}
\begin{split}
\mathcal{H}_{\ve'}\left(\mathcal G^{j}_{[R_0,M]}\big|L^1(\R^d)\right)&\leq\mathcal{H}_{\ve'}\left(\mathcal{F}^{C_d2^j}_{[R_1, C_22^{-j}]}\big|L^1(\R^d)\right)\\
&~\leq~C(1+|\log_2 R_1|+|\log_2 C_2|+j)\cdot {C_22^{-j}\over \mathcal{L}^d\left(\left\{\tilde{\mathfrak d}<{\varepsilon'\over 2C_d d^{3/2} C_2}\right\}\right)},
\end{split}
\end{equation*}
which implies that 
\begin{equation*}
\begin{split}
\mathcal{H}_{I\ve'}\left( \mathcal{D}^I_{[R_0,M]}\big|L^1(\R^d)\right)&\leq \mathcal{H}_{I\ve'}\left( \sum_{j=0}^{I-1} \mathcal G^{j}_{[R_0,M]}\big|L^1(\R^d)\right)~\leq~\sum_{j=0}^{I-1}\mathcal{H}_{\ve'}\left(\mathcal G^{j}_{[R_0,M]}\big|L^1(\R^d)\right)\\
&\leq\sum_{j=0}^{I-1}C(1+|\log_2 R_1|+|\log_2 C_2|+j)\cdot {C_22^{-j}\over \mathcal{L}^d\left(\left\{\tilde{\mathfrak d}<{\varepsilon'\over 2C_d d^{3/2} C_2}\right\}\right)}\\
&\leq CC_2\cdot {4+2|\log_2 R_1|+2|\log_2 C_2|\over  \mathcal{L}^d\left(\left\{\tilde{\mathfrak d}<{\varepsilon'\over 2C_d d^{3/2} C_2}\right\}\right)}.
\end{split}
\end{equation*}
Recalling (\ref{eqn:app-d}), for every $\ve>0$ sufficiently small, choose
\begin{equation*}
I=\left\lfloor \log_2\left(4\Lambda C_2\over \ve\right)\right\rfloor + 1\qquad\mathrm{and}\qquad \ve'={\ve\over 2I},
\end{equation*}
we finally obtain that 
\begin{equation*}
\mathcal{H}_{\ve}\left(\mathcal{D}_{[R_0,M]}\big|L^1(\R^d)\right)\leq\mathcal{H}_{\ve/2}\left( \mathcal{D}^I_{[R_0,M]}\big|L^1(\R^d)\right)\leq CC_2\cdot {4+2|\log_2 R_1|+2|\log_2 C_2|\over  \mathcal{L}^d\left(\left\{\tilde{\mathfrak d}<{\varepsilon\over 8C_d d^{3/2} C_2\log_2(1/\ve)}\right\}\right)},
\end{equation*}
which completes the proof.
\end{proof}

With the same argument, we establish an upper bound for the $\varepsilon$-entropy of the set $\nabla \mathcal{U}^{1}{[R_0,M]}$ in $L^1(\mathbb{R}^d)$. As a consequence of the Sobolev inequality, this yields a sharper bound on $\mathcal{H}_{\varepsilon}\big(\mathcal{U}^{1}_{[R_0,M]}\big|W_0^{1,1}(\mathbb{R}^d)\big)$ than the one obtained in Proposition \ref{Prop:final_cover_case_1}. Introduce the  quantity
\begin{equation*}
\Delta(h):=\max_{|\bar{z}|\leq \Lambda}\left( \sup \Big\{ \big| \nabla L(z) - \nabla L(\bar z) \big|, z \in B^d_h(\bar{z}) \Big\}\right),\qquad h\geq 0,
\end{equation*}
and set $A_d:=\lceil4C_dd^{3/2}\rceil$ and $M_\Lambda:=\max_{|z|\leq\Lambda}|\nabla L(z)|$. We prove the following Theorem.
\begin{theorem}
\label{Theo:cover_gradient}
For every $\ve>0$ sufficiently small, it holds
\begin{equation}\label{eqn:cov-p}
\mathcal{H}_\varepsilon\left(
\nabla\mathcal{U}_{[R_0,M]}^1\,\big|\, L^1(\R^d)
\right)~\leq~\frac{CC_3}{\mathcal{L}^d\left(\left\{\tilde{\mathfrak d}<\Delta^{-1}\left(\frac{\varepsilon}{4A_d C_2\log_2(4C_2M_\Lambda/\varepsilon)}\right)\right\}\right)}.
\end{equation}
\end{theorem}
\begin{proof} Since $H$ is strictly convex, it holds
\begin{equation*}
\nabla\mathcal{U}^{1}_{[R_0,M]}=\left\{\nabla u_1: u_1\in \mathcal{U}^{1}_{[R_0,M]} \right\}=\left\{\nabla L({\bf d}):{\bf d}\in \mathcal{D}_{[R_0,M]} \right\}.
\end{equation*}
As shown in the proof of Theorem \ref{Theo:comapct_estim_1} that for every $I\geq 1$, we have
\[
 \mathcal{D}^I_{[R_0,M]}\subseteq \sum_{j=0}^{I-1} \mathcal{F}^{C_d2^j}_{[R_1, C_22^{-j}]}.
\]
Moreover, from the proof of Lemma \ref{Lem:Co-F}, for every $j=0,\ldots,I-1$ and $h>0$, we can choose a piecewise constant approximation $\tilde{\bfg}_j$ such that
\[
\{\tilde{\bfg}_j\neq0\}\subseteq\Omega_j,\qquad
\|\bfg_j-\tilde{\bfg}_j\|_\infty\leq 2C_dd^{3/2}2^jh.
\]
Denote by $P_\Lambda$ the orthogonal projection onto $\overline B^d_\Lambda(0)$ and set
\[
\tilde{\bf d}_I:=P_\Lambda\left(\sum_{j=0}^{I-1}\tilde{\bfg}_j\right),\qquad A_d:=\lceil4C_dd^{3/2}\rceil,\qquad M_\Lambda:=\max_{|z|\leq\Lambda}|\nabla L(z)|.
\]
By the nonexpansiveness of the projection, for $x\in\mathcal Q_{-j-1}\backslash\mathcal Q_{-j}$, $0\leq j<I$, we have
\[
|{\bf d}_I(x)-\tilde{\bf d}_I(x)|\leq\sum_{i=0}^{j}|\bfg_i(x)-\tilde{\bfg}_i(x)|\leq A_d2^jh.
\]
On $\mathcal Q_0$ only the term with index zero contributes. By convexity of $\overline B^d_\Lambda(0)$, for $z,z'$ in this ball with $|z-z'|\leq nh$, $n\in\mathbb N$, we have $|\nabla L(z)-\nabla L(z')|\leq n\Delta(h)$. Recalling that ${\bf d}_I={\bf d}$ on $\mathcal Q_{-I}$ and that all functions vanish outside $B^d_{R_1}(0)$, we obtain
\[
\|\nabla L({\bf d})-\nabla L(\tilde{\bf d}_I)\|_{L^1(\R^d)}
\leq 2M_\Lambda C_22^{-I}+A_d C_2(I+1)\Delta(h).
\]
For every $\ve>0$ sufficiently small, choose
\[
I=\left\lfloor\log_2(4C_2M_\Lambda/\ve)\right\rfloor+1,
\qquad h=\Delta^{-1}\left(\frac{\ve}{2A_d C_2(I+1)}\right).
\]
Here the inverse is understood as the largest admissible radius (for sufficiently small arguments). The approximation error is at most $\ve$. Moreover, the counting estimate in the proof of Lemma \ref{Lem:Co-F} gives
\[
\log_2\#\{\nabla L(\tilde{\bf d}_I)\}
\leq C\sum_{j=0}^{I-1}\frac{(1+|\log_2 R_1|+|\log_2 C_2|+j)C_22^{-j}}{|P_h|}
\leq\frac{CC_3}{\mathcal L^d(\{\tilde{\mathfrak d}<h\})}.
\]
Since $I+1\leq2\log_2(4C_2M_\Lambda/\ve)$ for sufficiently small $\ve$, this yields (\ref{eqn:cov-p}).
\end{proof}
Thanks to Sobolev inequality, one immediately  obtains that
\begin{corollary} 
For every $\ve>0$ sufficiently small, it holds
\begin{equation*}
\mathcal{H}_\varepsilon\left(\mathcal{U}_{[R_0,M]}^1\,\big|\,W^{1,1}(\R^d)\right)~\leq~\frac{CC_3}{\mathcal{L}^d\left(\left\{\tilde{\mathfrak d}<\Delta^{-1}\left(\frac{\varepsilon}{CC_2\log_2(4C_2M_\Lambda/\varepsilon)}\right)\right\}\right)}.
\end{equation*}
\end{corollary}

\appendix

\section{Examples}
\label{S:example}
We gather here some examples illustrating the possible geometric structures of the optimal-ray relation for general Lagrangians. In particular, these examples show that the sections of the optimal-ray relation need not be convex and that optimal rays may fail to cover the entire space.
\subsection{$R_w$ is not convex for $L$-cyclically monotone functions}
\label{Ss:Rw_not_convex}
In this example we show that unless $L$ is the parabola,  the section $R_w$ of the set of optimal rays is in general not a singleton and non convex. Consider the Lagrangian $L:\R^2\to\R$ defined as
\begin{equation*}
L(q) = \max \{ 0, |q|^2 - 4 \big\},
\end{equation*}
and the function $u^+:\R^2\to\R$ is defined by 
\begin{equation*}
u^+(x) = \min \Big\{ L(x - (1,0)), L(x - (-1,0)), - 1 + L(x - (0,2)) \Big\},\qquad \forall x\in \R^2.
\end{equation*}
Thus, it holds
\begin{equation*}
u^+(1,0) = u^+(-1,0) =  u^{+}(0,2-\sqrt{5}) = 0.
\end{equation*}
By formula $u^-(y) = \max_{x\in\R^2}\{u^+(x)-L(x-y)\}$, we get 
\begin{equation*}
u^{-}(1,0) = u^-(-1,0) = 0\qquad\mathrm{and}\qquad u^-(0,2) = -1.
\end{equation*}
Hence,  by (\ref{Equa:R_optimal_ray_rel}) and 
\begin{equation*}
L(2,0) = L(-2,0) = 0\qquad\mathrm{and}\qquad L(0,-\sqrt{5}) = 1,
\end{equation*}
we have that
\begin{equation*}
[x,y] = \big[(1,0),(-1,0)\big], \ \big[(-1,0),(1,0)\big], \ \big[(0,2-\sqrt{5}),(0,2)\big]
\end{equation*}
are optimal rays.
In Cayley's coordinates these rays become
\begin{equation*}
[w,z] = \big[(0,0),(1,0)\big],\ \big[(0,0),(-1,0)\big], \ \big[(0,2-\sqrt{5}/2),(0,-\sqrt{5}/2)\big].
\end{equation*}
In particular, if $R_w$ were convex, then $[(0,0),(0,0)]$ would be an optimal ray. In this case, the $L$-monotonicity of $R$ yields a contradiction that
\begin{equation*}
\begin{split}
1 &= L((0,0)) + L(2(0,-\sqrt{5}/2)) \\
&\leq L \big( (0,0) + (0,-\sqrt{5}/2) + (0,2 - \sqrt{5}/2) \big) + L \big( (0,0) + (0,-\sqrt{5}/2) - (0,2 - \sqrt{5}/2) \big) \\
&= L (0,2-\sqrt{5}) + L(0,-2) = 0.
\end{split}
\end{equation*}
Observe finally that the values of $L$ which are needed in the computations are
\begin{equation*}
L(\pm 2,0) = L(0,-2) = L(0,2-\sqrt{5}) = 0, \ L(0,-\sqrt{5}) = 1,
\end{equation*}
so that we can smooth the function in the set $2 \leq |q| \leq \sqrt{5}$ and have the same conclusion for a smooth Lagrangian.
\subsection{Domain of $R$ is not $\R^d$}\label{Ss:domain_R_wz} In this example, we show that the domain $P_w R$ is not the whole $\R^d$, and cannot be extended to $\R^d$ while preserving the $L$-monotonicity. Indeed, consider the strictly convex Lagrangian $L:\R^2\to\R$ defined by
\begin{equation*}
L(q) = |q|^4 = \big( q_1^2 + q_2^2 \big)^2,
\end{equation*}
and the set of points
\begin{equation*}
Z_2~=~\{(i,j)\in \mathbb{Z}^2~:~i+j\in 2 \mathbb{Z}\}.
\end{equation*}
The function $u_1:\R^2\to\R$ is computed by 
\begin{equation}
\label{Equa:sol_exampl_2}
u_1(x)~=~\min_{(i,j)\in Z_2} \{ L(x-(i,j)) \},\qquad \forall x\in \R^2.
\end{equation}
For $\bar x = (\bar x_1,\bar x_2)\in \R^2$, we set
\begin{equation*}
V_{(\bar x_1,\bar x_2)}:=\left\{x\in \R^2:|x_1-\bar x_1|+|x_2-\bar x_2|\leq 1\right\}.
\end{equation*}
By a direct computation, we have the following
\begin{equation}
\label{Equa:symmetry_solution_conter_R}
u_1(x)=\left[(x_1-i)^2+(x_2-j)^2\right]^2\qquad\forall x\in V_{(i,j)}, (i,j) \in Z_2.
\end{equation}
In particular, this implies that 
\begin{equation}
\label{Equa:first_prop_u_1_q_4}
u_1(x)~=~u_1(x+(i,j))\qquad\forall x\in\R^2, (i,j)\in Z_2,
\end{equation}
and 
\begin{equation*}
u_1(x_1,x_2) = u_1(-x_1,x_2) = u_1(x_1,-x_2) = u_1(-x_1,-x_2) \qquad\forall (x_1,x_2)\in V_{(0,0)}.
\end{equation*}

\noindent  {\bf 1.} Let us compute $u_0:\R^2\to\R$ using the formula
\begin{equation*}
u_0(y)~=~\max_{x\in\R^2} \big\{ u_1(x)-L(x-y) \big\},\qquad\forall y\in \R^2.
\end{equation*}
From the first property of $u_1$, formula \eqref{Equa:first_prop_u_1_q_4}, we have the following: 
\begin{equation*}
u_0(y)~=~u_0(y+(i,j))\qquad\forall y\in \R^2, (i,j)\in Z_2.
\end{equation*}
Thus, it is sufficient to compute for $y\in V_{(0,0)}$. In this case, we claim that 
\begin{equation}
\label{Equa:reduc_dual_exampl_2}
u_0(y)~=~\max_{x \in V_{(0,0)}} \big\{ u_1(x)-L(x-y) \big\} ~=~ \max_{x \in V_{(0,0)}} \big\{ |x|^4-|x-y|^4 \big\}.
\end{equation}
Indeed, for any $x\in V_{(i,j)}$, set $\bar{x}=x-(i,j)\in V_{(0,0)}$. We have \eqref{Equa:symmetry_solution_conter_R}
\begin{equation}
\label{Equa:second_prop_u_1_q_4}
u_1(x) = u_1(\bar{x}) = u_1 (-\bar{x}_1,\bar{x}_2) = u_1 (\bar{x}_1,-\bar{x}_2) =u_1 (-\bar{x}_1, -\bar{x}_2)`.
\end{equation}
Since $y \in V_{(0,0)}$, it holds 
\begin{equation*}
|x-y| \geq \min \Big\{ |\bar{x}-y|, |(-\bar x_1,\bar x_2)-y|, |(\bar x_1,-\bar x_2)-y|, |(-\bar x_1,-\bar x_2)-y| \Big\},
\end{equation*}
and hence
\begin{equation*}
L(x-y)~\geq~\min \Big\{ L(\bar{x}-y), L((-\bar x_1,\bar x_2)-y), L((\bar x_1,-\bar x_2)-y), L((-\bar x_1,-\bar x_2)-y) \Big\},
\end{equation*}
Thus, we derive
\begin{equation*}
\begin{split}
u_1(x)-L(x-y) &\leq~ \max\Big\{u_1(\bar{x}) - L(\bar x-y), u_1(\bar x_1,-\bar x_2) - L((\bar x_1,-\bar x_2) - y), \\
& \qquad \qquad \ \  u_1(-\bar  x_1,\bar x_2)-L((-\bar x_1,\bar x_2)-y), u_1(-\bar  x_1,-\bar x_2)-L((-\bar x_1,-\bar x_2)-y) \Big\}\\
&\leq~\max_{x\in V_{(0,0)}} \big\{ u_1(x)-L(x-y) \},
\end{split}
\end{equation*}
and (\ref{Equa:symmetry_solution_conter_R}) implies (\ref{Equa:reduc_dual_exampl_2}).
\medskip

\noindent {\bf 2.} Next, by the second inequality of (\ref{Equa:symmetry_solution_conter_R}), we have 
%
%
\begin{equation*}
u_0(y_1,y_2)=u_0(y_2,y_1)=u_0(-y_1,y_2)=u_0(y_1,-y_2)=u_0(-y_1,-y_2)\quad\forall (y_1,y_2)\in V_{(0,0)},
\end{equation*}
 Hence, we only need to compute $u_0(y)$ for all
\begin{equation*}
y \in V^+_{(0,0)}~:=~V_{(0,0)} \cap \big\{ (y_1,y_2)\in [0,\infty)\times [0,\infty):y_1 \leq y_2 \big\}.
\end{equation*}
Given $y\in V^+_{(0,0)}$, we have 
\[
u_0(y)=\max_{x \in V_{(0,0)}} \big\{ |x|^4-|x-y|^4 \big\}= \max_{x\in V^+_{(0,0)}} \big\{ |x|^4-|x-y|^4 \big\}.
\]
%
%
%
For every $x\in  V^+_{(0,0)} \backslash \{0\}$, set ${\mathbf e}_x=\displaystyle\frac{x}{|x|}$. Let $f_x{x}:[0,1]\to\R$ be such that 
\begin{equation*}
f_{x}(t)=t^4-|t{\bf e}_x-y|^4=4t^3 \langle {\bf e}_x,y\rangle +4t \langle {\bf e}_x,y\rangle |y|^2-4t^2 \langle {\bf e}_x,y\rangle^2-2t^2|y|^2 - |y|^4.
\end{equation*} 
Notice that  $\displaystyle\frac{|y|}{\sqrt{2}} \leq \langle {\bf e}_x, y \rangle \leq |y|$, we estimate 
\begin{equation*}
\begin{split}
f_x'(t) &= 12t^2 \langle {\bf e}_x,y\rangle +4\langle {\bf e}_x,y\rangle |y|^2-8t \langle {\bf e}_x,y\rangle^2-4t|y|^2\\
&\geq 4t\cdot\left(2\sqrt{3}~\langle {\bf e}_x,y\rangle |y|-2\langle {\bf e}_x,y\rangle^2- |y|^2\right) \\
&\geq 4t\cdot\left(2\big(\sqrt{3}-1\big)\langle {\bf e}_x,y\rangle |y|-|y|^2\right)\\
&\geq 4t\cdot |y|^2\left(\sqrt{2}\big(\sqrt{3}-1\big)-1\right)~\geq~0,\qquad\forall t\geq 0,
\end{split}
\end{equation*}
and hence the function $f_x$ is strictly increasing in $[0,\infty)$. This implies that 
\begin{equation*}
\begin{split}
u_0(y) &= \max_{x\in V^+(0,0)\backslash \{0\}}f_x(1)= \max_{x=(x_1,1-x_2),x_1\in [0,1/2]}f_x(1).
\end{split}
\end{equation*}
For every $t\in [0,1/2]$, we compute 
\begin{equation*}
\begin{split}
f_{(t,1-t)}(1)-f_{(0,1)}(1)&= \left[(t^2+(1-t)^2)^2-((t-y_1)^2+(1-t-y_2)^2)^2\right]-\big[ 1-(y_1^2+(1-y_2)^2)^2 \big]\\
&=4tg_1(t)
\end{split}
\end{equation*}
for some function 
\[
g_1(t)=2(y_1-y_2)t^2+t(2-(1-y_2+y_1)^2-y_1^2-(1-y_2)^2)+(1-y_2+y_1)[y_1^2+(1-y_2)^2]-1.
\]
If $y_1=y_2$ then 
\begin{equation*}
f_{(t,1-t)}(1)-f_{0,1}(1)=4t(t-1)(1-y_1^2-(1-y_1)^2)~\leq~0,\qquad\forall t\in [0,1/2].
\end{equation*}
Otherwise, since $(y_1,y_2)\in V^+_{(0,0)}$, it holds that $y_2-y_1>0$ and the maximum of the parabola $g_1(t)$
\begin{equation*}
\begin{split}
\bar{t}&= \frac{1-(1-y_2)^2-y_1^2-(1-y_2)y_1}{2(y_2-y_1)} \geq \frac{1-(1-y_2+y_1)^2}{2(y_2-y_1)} = {2+y_1-y_2\over 2} \geq {1\over 2}.
\end{split}
\end{equation*}
This implies that 
\begin{equation*}
\max_{t\in [0,1/2]} g_1(t)=g_1(1/2)=(y_1-y_2)\Big(\frac{1}{2}+y_1^2+(1-y_2)^2\Big)-(1-y_2)y_1\leq 0.
\end{equation*}
Hence, $\displaystyle f_{(0,1)}(1)=\max_{t\in [0,1/2]}f_{(t,1-t)}(1)$, and 
\begin{equation*}
u_0(y) =  f_{(0,1)}(1)=1-|y-(0,1)|^4.
\end{equation*}
Summing up, we have proved that the functions $u_0$ and $u_1$ are defined by 
\begin{equation*}
u_1(x+(i,j))=u_1(x)=|x|^4\qquad\forall x\in V_{(0,0)}, (i,j)\in Z_2,
\end{equation*}
and 
\begin{equation*}
u_0(y+(i,j))=u_0(y)=1-|y-(0,1)|^4\qquad\forall y\in V_{(0,1)}, (i,j)\in Z_2.
\end{equation*}
\\
\noindent {\bf 3.} From (\ref{Equa:R_optimal_ray_rel}), the optimal rays relation is 
\begin{equation*}
R~=~\bigcup_{(i,j)\in {Z_2}}~\left[((i,j),(i,j))+ V_{(0,0)}\times \{(0,0)\} \cup \{(0,1)\times V_{(0,1)}\} \right].
\end{equation*}
In Cayley's coordinates, this set becomes
\begin{equation*}
\begin{split}
\overline{R} = \bigcup_{(i,j)\in {Z_2}}~\bigg[ ((i,j),(0,0)) + \Big( & \Big\{(w,w):w\in {1\over 2}V_{(0,0)}\Big\}  \cup \Big\{(w+(0,1),-w):w\in {1\over 2}V_{(0,0)}\Big\}\Big) \bigg].
\end{split}
\end{equation*}
The set 
\begin{equation*}
\begin{split}
P_w\overline{R} &= \bigcup_{(i,j)\in {Z_2}} (i,j) + \Big[ \frac{1}{2} V_{(0,0)} \cup \Big( (0,1) + \frac{1}{2} V_{(0,0)} \big) \Big] = \bigcup_{(i,j) \in \mathbb Z^2} (i,j) + \frac{1}{2} V_{(0,0)}
\end{split}
\end{equation*}
is not the whole $\mathbb R^2$. In particular, the region 
\begin{equation*}
\Big(\frac{1}{2},\frac{1}{2}\Big)+\frac{1}{2} \cdot \mathrm{int} ( V_{(0,0)})
\end{equation*}
has not optimal ray crossing at $t=1/2$.  Moreover, it cannot be filled by preserving the cyclical monotonicity. Indeed, assume by a contradiction that one can add the point $w=(1/2,1/2)$ with the corresponding $z=(z_1,z_2)$ at time $t=1/2$. Since $((1/2,0), (1/2,0))\in \overline{R}$, the $L$-monotonicity relation in (\ref{Eq:cayley_L_mono}) implies that 
\begin{equation}
\label{Equa:ee1}
\begin{split}
1+16(z_1^2+z_2^2)^2 &= L(1,0)+L(2z_1,2z_2) \\
&\leq L(z_1+1/2,z_2+1/2)+L(z_1+1/2,z_2-1/2) \\
&= \left(z_1^2+z_2^2+1/2+z_1+z_2\right)^2+\left(z_1^2+z_2^2+1/2+z_1-z_2\right)^2.
\end{split}
\end{equation}
Similarly, since $((1/2,1),(-1/2,0)) \in \overline{R}$, one has
\begin{equation}
\label{Equa:ee2}
1+16(z_1^2+z_2^2)^2 \leq \left(z_1^2+z_2^2+1/2-(z_1+z_2)\right)^2+\left(z_1^2+z_2^2+1/2-(z_1-z_2)\right)^2.
\end{equation}
Thus, adding \eqref{Equa:ee1} and \eqref{Equa:ee2}
\begin{equation*}
2+32(z_1^2+z_2^2)^2~\leq~4 (z_1^2+z_2^2+1/2)^2+2(z_1+z_2)^2+2(z_1-z_2)^2.
\end{equation*}
Equivalently,
\begin{equation*}
\begin{split}
0 &\geq ~1+16(z_1^2+z_2^2)^2- [2(z_1^2+z_2^2)^2+4(z_1^2+z_2^2)+1/2]\\
&=14(z_1^2+z_2^2)^2-4(z_1^2+z_2^2)+1/2~=~{1\over 2}\cdot \left(12(z^2_1+z_2^2)^2+(4z_1^2+4z_2^2-1)^2\right),
\end{split}
\end{equation*}
and it yields a contradiction.
\begin{remark} In the previous example,  if we neglect the  $L$-monotonicity, $\bar R$ can be completed by defining
\[
 \bar R(w)=\bigg( \frac{1}{2}, \frac{1}{2} \bigg)-(w_2,w_1),\qquad \forall w\in \Big(\frac{1}{2},\frac{1}{2}\Big)+\frac{1}{2} \cdot \mathrm{int} ( V_{(0,0)}).
\]
Clearly the segments
\begin{equation*}
w + \tau \bar R(w), \qquad \tau \in (-1,1)
\end{equation*}
are disjoint, and their end points are now
\begin{equation*}
w - \bar R(w) = (1/2,1/2) + \big\{ (y,y), |y| < 1/2 \big\}, \quad w + \bar R(w) = (1/2,1/2) + \big\{ (y,-y), |y| < 1/2 \big\}.
\end{equation*}
The extension to all other regions $(i/2,j/2) + \mathrm{int}\, V_{(0,0)}/2$ is straightforward.
\end{remark}
\subsection{No continuous extension with segments}
\label{Sss:no_segments_complet}
%
%
In this example we show that in general it is not possible to fill the holes of $\bar R$ (see the previous example) with segments with disjoint interior. Note that segments are the geodesics for the Euclidean distance, so that they are the natural candidates for such a completion of the set of optimal rays.
\medskip

\noindent {\bf 1.} Given a constant $\delta \geq 0$, we consider a convex symmetric and Lagrangian $L_{\delta}:\R^2\to\R$ such that 
\begin{equation*}
L_\delta(q) = \delta |q|^4 + \max \big\{ |q_1|, 2|q_1| + |q_2| - 1 \big\}\comme{,}
\end{equation*}
and the initial data 
\begin{equation*}
u_0(y) =
\begin{cases}
0 & y \in 2\mathbb{Z}^2, \\
+ \infty & \text{otherwise}.
\end{cases}
\end{equation*}
For any $(i,j)\in\mathbb{Z}^2$, the Voronoi cells are
\begin{equation*}
V_{(i,j)} = (2i,2j)+\big\{ (x_1,x_2)\in\R^2:\max\{|x_1|,|x_2|\}\leq 1 \big\},
\end{equation*}
At time $t=1$, the solution $u_{1,\delta}:\R^2\to\R$ is computed by 
\[
u_{1,\delta}(x)=\min_{(i,j)\in \mathbb{Z}^2} L(x-2(i,j)),\qquad\forall x\in \R^2.
\]
For any $(i,j)\in\mathbb{Z}^2$, the Voronoi cells are
\begin{equation*}
V_{(i,j)} = (2i,2j)+\big\{ (x_1,x_2)\in\R^2:\max\{|x_1|,|x_2|\}\leq 1 \big\},
\end{equation*}
It is clear that 
\begin{equation*}
u_{1,\delta}(x) = u_{1,\delta}(x+(2i,2j))=L_{\delta}(x), \qquad \forall (i,j)\in \mathbb{Z}^2, x\in V_{(0,0)}.
\end{equation*}
Let us now compute its dual function
\begin{equation*}
u_{0,\delta}(y)=\max_{x \in \R^2} \big\{ u_{1,\delta}(x) - L_\delta (x-y) \big\}.
\end{equation*}
As in the previous example, due to the periodicity and symmetry of $u_{1,\delta}$, one has that 
\begin{equation*}
u_{0,\delta}((2i,2j)+y) = u_{0,\delta}(y) = u_{0,\delta}(-y_1,y_2) = u_{0,\delta}(y_1,-y_2) = u_{0,\delta}(-y_1,-y_2) \quad \forall (i,j)\in\mathbb{Z}^2,
\end{equation*}
and for all $y \in V^+_{(0,0)}:= V_{(0,0)} \cap [0,\infty) \times [0,\infty)$, 
\begin{equation*}
u_{0,\delta}(y) = \max_{x\in V^+_{(0,0)}} \big\{ u_{1,\delta}(x) - L_\delta(x-y) \big\} = \max_{x\in V^+_{(0,0)}} \big\{ L_\delta(x)-L_\delta(x-y) \big\}.
\end{equation*}
Thus,  it suffices to restrict both $x$ and $y$ to the region  $V^+_{(0,0)}$.

\medskip

\noindent {\bf 2.} Now, we compute 
\[
R_{\delta}:=\{(x,y)\in \R^d\times\R^d: u_{0,\delta}(y)=u_{1,\delta}(x) - L_\delta(x-y)\}.
\]
{\bf Case 1:} In the case $\delta=0$, for all  $x,y\in V^+_{(0,0)}$, it holds
\begin{equation*}
\begin{split}
L_0((1,1)) - L_0&((1,1)-y)+L_0(x-y) \\
&= ~\min\{1+y_1,2y_1+y_2\}+\max\{|x_1-y_1|, 2|x_1-y_1|+|x_2-y_2|-1\}\\
&= \begin{cases}
1+y_1+\max\{|x_1-y_1|, 2|x_1-y_1|+|x_2-y_2|-1\} & y_1+y_2>1, \\
2y_1+y_2+\max\{|x_1-y_1|, 2|x_1-y_1|+|x_2-y_2|-1\} & y_1+y_2\leq 1,
\end{cases}\\
&\geq\begin{cases}
1+x_1 & y_1+y_2>1, \\
\max\{x_1+y_1+y_2, 2x_1+x_2-1\} & y_1+y_2\leq 1,
\end{cases}\\
&\geq L(x).
\end{split}
\end{equation*}
The equality holds if only if 
\begin{equation*}
\begin{split}
(x,y) \in R^+_{(0,0)} := \Big[& V^+_{(0,0)} \times \{(0,0)\} \Big] \cup \Big[ \{(1,1)\} \times V^+_{(0,0)} \Big] \\
&\qquad\quad \bigcup \Big[ \big\{ (x,y) \in V^+_{(0,0)}\times V^+_{(0,0)} : y_1+y_2\leq x_1+x_2-1\big\} \Big].
\end{split}
\end{equation*}
Thanks to the symmetry of $u_{1,0}$ and $u_{0,0}$, we have 
\begin{equation*}
\begin{split}
R^0_{(0,0)} &:=\{(x,y)\in V_{(0,0)}\times  V_{(0,0)}: u_{0,\delta}(y)=u_{1,\delta}(x) - L_\delta(x-y)\}\\
&~= R^+_{(0,0)} \bigcup \Big\{ \big( (-x_1,x_2), (-y_1,y_2) \big) : (x,y)\in R^+_{(0,0)}\Big\}\\
&\qquad\quad~~ \bigcup \Big\{ \big( (x_1,-x_2), (y_1,-y_2) \big) : (x,y)\in R^+_{(0,0)}\Big\} \bigcup \big( -R^+_{(0,0)} \big).
\end{split}
\end{equation*}
%
Hence, the set of optimal rays is
\begin{equation*}
R_{0} = \bigcup_{c\in \mathbb{Z}^2} (2c,2c) + R^{0}_{(0,0)}.
\end{equation*} 
\noindent {\bf Case  2.} For the case $\delta>0$, let us first consider the strictly convex Lagrangian $\bar{L}_{\delta}:\R^2\to\R$ such that 
\begin{equation*}
\bar{L}_{\delta}(q) = \delta |q|^4=\delta (q^2_1+q_2^2)^2 \qquad \forall q\in\R^2.
\end{equation*}
and the function 
\begin{equation*}
\bar{u}_{1.\delta}(x+(2i,2j)) = \bar{u}_{1,\delta}(x) = \delta |x|^4\qquad\forall x\in V_{(0,0)}, (i,j)\in\mathbb{Z}^2.
\end{equation*}
The duality of $\bar{u}_{1,\delta}$ is
\begin{equation*}
\bar{u}_{0,\delta}(y) = \max_{x\in\R^2} \{\bar{u}_{1,\delta}(x) - \delta |x-y|^4\}\qquad \forall y\in \R^2.
\end{equation*}
By the symmetry and the periodicity of $\bar{u}_{1,\delta}$, for every $y\in V^+_{(0,0)}, (i,j)\in \mathbb{Z}^2$, it holds 
\begin{equation*}
\bar{u}_{0,\delta}(y+(2i,2j)) = \bar{u}_{0,\delta}(y) = \bar{u}_{0,\delta}(y_1,y_2) = \bar{u}_{0,\delta}(-y_1,y_2) = \bar{u}_{0,\delta}(-y_1,-y_2).
\end{equation*}
Moreover, for every  $y\in V^+_{(0,0)}\backslash \{(0,0)\}$, by the computations in the previous example, we have 
\begin{equation*}
\underset{x\in  V^+_{(0,0)}}{\mathrm{argmax}}~\{|x|^4 -|x-y|^4\} ~=~\{(1,1)\}\quad\mathrm{and}\quad \bar{u}_{0,\delta}(y) = \delta |(1,1)|^4 - \delta |(1,1) -(y_1,y_2)|^4.
\end{equation*}
Hence, since the maximum for computing $u_{0,0}(y),\bar u_{0,\delta}(y)$ is reached for both Lagrangians at $x=(1,1)$, the set of optimal rays $R_\delta$ associated to $L_{\delta}$ and $u_{0,\delta}$ is the intersection of both  optimal sets:
\begin{equation*}
R_{\delta} = \bigcup_{c \in \mathbb{Z}^2} (2c,2c) + R^{\delta}_{(0,0)}
\end{equation*}
with 
\begin{equation*}
\begin{split}
R^{\delta}_{(0,0)} &= V_{(0,0)}\times \{(0,0)\} \bigcup \{(1,1)\}\times V^+_{(0,0)}\bigcup  \{(-1,1)\}\times \big[(-1,0)+V^+_{(0,0)}\big]\\
& \qquad\qquad\quad  \bigcup \{(1,-1)\}\times \big[(0,-1)+V^+_{(0,0)} \big] \bigcup \{(-1,-1)\}\times \big[(-1,-1)+V^+_{(0,0)}\big].
\end{split}
\end{equation*}
In Cayley's transform, the set 
\[
P_w(R_{\delta}) = \bigcup_{i+j\in 2\mathbb{Z}} \left[(i,j)+{1\over 2} V_{(0,0)}\right]
\]
is not the whole $\R^2$, and there is a unique continuous extension with segments with no common points in their relative interior and with the segments in $R_\delta$. Indeed, consider the set
\begin{equation*}
(1,0) + \frac{1}{2} \mathrm{int}(V_{0,0}) \nsubseteq P_w(R_{\delta}).
\end{equation*}
The connected open region corresponding to this set in the complement of $R_\delta$ is the set
\begin{equation*}
(1-t) \big\{ (y_1,0), 0 < y_1 < 2 \big\} + t \big\{ (1,x_2), -1 < x_2 < 1 \big\},
\end{equation*}
and any segment lying in this region picks unique points $(y_1,0)$ and $(0,x_2)$.
\medskip

\noindent {\bf  3.} We are now perturbing the Lagrangian $L_{\delta}$ at small neighborhood of four points $(\pm 1,0)$ and $(0,\pm 1)$ such that there is not continuous extension of $R_\delta$ with segments. More precisely, by taking for some parameters $\eta,\eta',\xi,\xi'>0$ with $\delta < \xi' < \xi<\xi'+\eta$, we set 
\begin{equation*}
\tilde{L}_{\delta}(x)= \max\Big\{L_{\delta},|x_1+\eta x_2|-\eta+\xi, \big|(1+\eta')x_1+\eta'x_2\big|-\eta'+\xi'\Big\},\qquad x\in \R^2.
\end{equation*}
The function $\tilde L_{\delta}:\R^2\to\R$ is symmetric. Moreover, there exist constants $0<r_1<r_2$ such that
\begin{equation*}
\tilde{L}_{\delta}(x) =
\begin{cases}
|x_1+\eta x_2|-\eta+\xi & \forall x\in B_{r_1}(0,\pm1), \\
\big|(1+\eta')x_1+\eta'x_2\big|-\eta'+\xi' & \forall x\in B_{r_1}(\pm1,0), \\
\text{some Lipschitz function} & \text{otherwise}, \\
L_{\delta}(x) & x\in \R^2\setminus \big[ B_{r_2}(0,\pm1) \cup  B_{r_2}(\pm1,0) \big].
\end{cases}
\end{equation*}
In particular, it holds
\begin{equation*}
\tilde{L}_{\delta}(x) = \xi,\qquad\forall x \in B_{r_1}(0,\pm 1) \cap \big\{|x_1+x_2\eta|=\eta\big\},
\end{equation*}
and 
\begin{equation*}
\tilde{L}_{\delta}(x)=1+\xi',\qquad\forall x \in B_{r_1}(\pm1,0) \cap \big\{ |(1+\eta')x_1+\eta'x_2|=1+\eta'\big\}.
\end{equation*}
Thus, let $\gamma_H:[-1,1]\to\R$ be the Lipschitz function whose grap
\[
\big\{ (x_1,\gamma_H(x_1)):x_1\in [-1,1] \big\}
\]
is the boundary between the Voronoi cells at $t=1$ that connects the two points $(\pm1,1)$. Similarly, let $\gamma_V: [-1,1] \to \R$ be the Lipschitz function whose graph
\[
\big\{ (\gamma_V(x_2),x_2):x_2\in [-1,1] \big\}
\]
is the boundary between the Voronoi cells at $t=1$ that connects the two points $(1,\pm1)$. By direct computation, there exists $\tilde{r}_1>0$ such that 
\begin{equation*}
\gamma_H(x_1) = \begin{cases} 1 & x_1\in [-1,-r_2[~\cup~]r_2,1], \\[2mm]
\displaystyle-\frac{x_1}{\eta}+1 & x_1\in [-\tilde{r}_1,\tilde{r}_1],
\end{cases}
\end{equation*}
and 
\begin{equation*}
\gamma_V(x_2) = \begin{cases} 1 & x_2\in [-1,-r_2[~\cup~]r_2,1], \\[2mm]
\displaystyle-\frac{\eta'x_2}{1+\eta'}+1 & x_2\in [-\tilde{r}_1,\tilde{r}_1].
\end{cases}
\end{equation*}
By the symmetry of $\tilde{L}_{\delta}$ and the initial data, the Voronoi cells at $t=1$ associated to the point $(0,0)$ at time $t=0$ is 
\[
\tilde{V}_{(0,0)}:=\Big\{ (x_1,x_2): -2 \leq x_2-\gamma_H(x_1)~\leq~0, -2 \leq x_1-\gamma_V(x_2)~\leq~0 \Big\}.
\]
On the other hand, let us compute
\begin{equation*}
\nabla L_{\delta}(1,1)-\nabla \tilde{L}_{\delta}(0,1) = (2+8\delta,1+8\delta)-(1,\eta)~=~(1+8\delta,1+8\delta-\eta)
\end{equation*}
and 
\begin{equation*}
\nabla L_{\delta}(1,1) - \nabla \tilde{L}_{\delta}(1,0) = (2+8\delta,1+8\delta)-(1+\eta',\eta')~=~(1+8\delta-\eta',1+8\delta-\eta').
\end{equation*}
Hence, for $\eta,\eta'>0$ sufficiently small, for all $y\in [0,\infty)\times [0,\infty)$ it holds
\begin{equation}
\label{Equa:der_tildeL_delta}
\big[ \nabla \tilde L_{\delta}(1,1) - \nabla \tilde{L}_{\delta}(0,1) \big] \cdot y \geq 0,\qquad \big[ \nabla \tilde L_{\delta}(1,1) - \nabla \tilde{L}_{\delta}(1,0) \big] \cdot y \geq 0.
\end{equation}
 By recalling that for $L_\delta$ when $y \in [0,1]^2 \setminus \{(0,0)\}$
\[
\underset{x\in [0,1]^2}{\mathrm{argmax}} \big\{ {L}_{\delta}(x) - {L}_{\delta}(x-y) \big\} = \{(1,1)\},
\]
one again deduces that for all $y \in [0,1]^2 \setminus \{(0,0)\}$ and $\eta,\eta',\xi \ll 1$
\[
\underset{x\in [0,1]^2}{\mathrm{argmax}} \big\{ \tilde{L}_{\delta}(x) - \tilde{L}_{\delta}(x-y) \big\} = \{(1,1)\}.
\]
Indeed, otherwise as $\eta,\eta',\xi \to 0$ there is a sequence $x_n$ such that
\begin{equation*}
\tilde L_\delta(x_n) - \tilde L_\delta(x_n-y) \geq \tilde L_\delta(x) - \tilde L(x-y) \quad \text{and} \quad x_n \to (1,1).
\end{equation*}
Since $\tilde L_\delta$ is changed only near the points $(\pm 1,0)$ and $(0,\pm 1)$, then $y$ must be in the neighborhood of $(\pm1 ,0)$ or $(0,\pm 1)$. On the other hand \eqref{Equa:der_tildeL_delta} implies that the maximum is reached at $(1,1)$. With the same argument, it also holds for all $y\in [-1,0]\times [0,1] \setminus \{(0,0)\}$
\[
\underset{x\in [-1,0] \times [0,1]}{\mathrm{argmax}} \{\tilde{L}_{\delta}(x)-\tilde{L}_{\delta}(x-y)\}~=~\{(-1,1)\}
\]
By the symmetry of $\tilde{L}_{\delta}$, the Voronoi cells at $t=0$ associated to the point $(1,1)$ at time $t=1$ is $(1,1)+\tilde{V}_{(0,0)}$. Therefore, the set of optimal rays associated to $\tilde{L}_{\delta}$ and $u_0$ is 
\begin{equation*}
\tilde{R}_{\delta}~=~\bigcup_{c\in\mathbb{Z}^2} \Big [(2c,2c)+\tilde{V}_{(0,0)}\times \{(0,0)\}\bigcup  \{(1,1)\}\times \{(1,1)+\tilde{V}_{(0,0)}\}\Big].
\end{equation*}
Again in the Cayley coordinates, the set 
\[
P_w(\tilde{R}_{\delta})~=~\bigcup_{i+j\in 2\mathbb{Z}} \left[(i,j)+{1\over 2} \tilde{V}_{(0,0)}\right]
\]
is not the whole $\R^2$. In particular, the interior of the set 
$$\tilde{W}_{(0,1)}:=(0,1)+{1\over 2} \tilde{V}_{(0,0)}$$
has an empty intersection with $P_w(\tilde{R}_{\delta})$.
\medskip

\noindent {\bf 4.} Finally, we show that  $\tilde{W}_{(0,1)}$ cannot  be filled up continuously with segments whose end points at $t=1$ lie on the boundary of the Voronoi cell at $t=1$ connecting the points $(\pm1,1)$ and at $t=0$ lie on the boundary of the Voronoi cell at $t=0$ connecting $(0,0), (0,2)$. Suppose, by contradiction, that such a continuous family of segments exists and that the segments do not intersect in their relative interiors. Since the boundary between the Voronoi cells at time $t=0$ connecting $(0,0), (0,2)$
\[
(-1,1) + \big\{ (\gamma_V(x_2),x_2):x_2\in [-1,1] \big\},
\]
the Lipschitz map $F:[-1,1]^2\to\R^2$ such that 
\[
F(x_1,x_2)~=~{1\over 2} \cdot \big[ (x_1+\gamma_V(x_2),x_2+\gamma_H(x_1))+(-1,1) \big]
\]
must be bijective onto $\tilde{W}_{(0,1)}$. A direct computation yields 
\begin{equation*}
DF(0)={1\over 2}
\begin{pmatrix}
1 & - {\eta'\over 1+\eta'} \\
-{1\over \eta} & 1
\end{pmatrix}\qquad\mathrm{and}\qquad DF(x)={ \mathbb{I}_2\over 2}\qquad\forall x\notin [-r_2,r_2]^2.
\end{equation*}
In particular, if $\eta <\displaystyle{\eta'\over 1+\eta'}$ then
\begin{equation*}
\det (DF)(0) < 0 \quad \mathrm{and} \quad \det(DF)(x) > 0 \qquad\forall x\notin [-r_2,r_2]^2.
\end{equation*}
Consider the map $h:[0,1]\times [-1,1]^2$ defined by 
\begin{equation*}
h(t,x)~=~(1-t) x+t (F(x)-F(0))\quad \forall (t,x)\in [0,1]\times [-1,1]^2,
\end{equation*}
such that 
\begin{equation*}
h(0,x) = x \qquad\mathrm{and}\qquad h(1,x)~=~F(x)-F(0).
\end{equation*}
By the definition of $\gamma_H$ and $\gamma_V$, we have 
\[
\begin{cases}
h_1(t,(\pm 1,0))= \displaystyle {\pm(2-t)\over 2},\qquad h_2(t,(\pm 1,x_2))=\displaystyle{(2-t)x_2\over 2},\\[2mm]
h_1(t,(x_1,\pm 1))=\displaystyle  {(2-t)x_1\over 2},\qquad h_2(t,(0,\pm 1))=\displaystyle {\pm(2-t)\over 2},
\end{cases}
\]
which implies that  
\begin{equation*}
h(t,x) = {2-t\over 2}\cdot (x_1,x_2) + {t\over 2} \cdot \big( \gamma_V(x_2)-1,\gamma_H(x_1)-1 \big) \neq 0,\qquad\forall (t,x) \in [0,1] \times \partial [-1,1]^2.
\end{equation*}
Using the homotopy invariance of the topological degree, we get
\begin{equation*}
\mathrm{deg}\left(F(x)-F(0), (-1,1)^2, 0\right) = \mathrm{deg}\left(Id, (-1,1)^2, 0\right) = 1.
\end{equation*}
Since $F(0)-F(0)=0$ and 
\begin{equation*}
\sign \left(\det (D(F(x)-F(0))\right)_{|x=0}=\sign \left(\det(DF(0))\right)=-1,
\end{equation*}
it holds
\[
\sum_{\{x\neq 0: F(x)-F(0=0\}}\sign(\det(D(F(x)-F(0))))=2.
\]
Hence, the equation $F(x)-F(0)=0$ has at least three solutions which yields   contradiction.

\begin{equation*}
\gls{frakd}(\overline{w}) = \max \Big\{ |z| : |z| + |\bar z| \leq \Lambda \ \text{and} \ L(\bar z + \overline{w}) + L(\bar z - \overline{w}) \geq L(\bar z + z) + L(\bar z - z) \Big\}.
\end{equation*}
\subsection{No complete subadditivity}
\label{Ss:no_complet_subad_frakd} In this example, we show that the function $\mathfrak d(w)$ defined in \eqref{Equa:frak_d} is in general not subadditive, thus requiring the construction of Section \ref{Ss:contruct_distance} in order to obtain a distance.
\medskip

\noindent {\bf 1.} Consider  a Lagrangian $L:\R^2 \to \R$ of the form
\begin{equation*}
L(q) = \frac{|q|^2}{2} + \varepsilon f(q),\qquad q\in\R^2.
\end{equation*}
If $\epsilon \ll 1$ and $f$ is at least uniformly $C^2$, then $L$ is uniformly convex.  
%
When $\epsilon = 0$, it holds
\begin{equation}
\label{Equa:distance_no_subadd}
\begin{cases}
\mathfrak d(w) = \displaystyle\max_{|z|+|\bar{z}|\leq \Lambda}\big\{|z|~:~|w|^2\geq |z|^2\big\} = |w|,\qquad |w|\leq \Lambda,\\[2mm]
 \mathfrak d^{-1}(h) = \partial B_{h}(0),\qquad 0<h< \Lambda.
\end{cases}
\end{equation}
For $\varepsilon>0$, we have  
\begin{equation*}
\mathfrak d(w) = \max_{|z|+|\bar{z}|\leq \Lambda}\left\{|z|:|w|^2-|z|^2 - \varepsilon \tilde{f}_{\bar{z}}(w,z)\geq 0\right\},
\end{equation*}
where the function $\tilde{f}_{\bar{z}}:\R^2\times \R^2\to \R$ is denoted by 
\begin{equation*}
\tilde{f}_{\bar{z}}(w, z) := f(\bar z + z) + f(\bar z - z) - f(\bar z + w) - f(\bar z - w).
\end{equation*}
Recall that for every $\e\in\partial B_1(0)$, the map $[0,\Lambda)\ni  t \mapsto \mathfrak d(t\e)$ is strictly increasing. Hence, for every $h\in (0,\Lambda)$ and $\varepsilon>0$ sufficiently small, the boundary of the sublevel set $\{\mathfrak d< h\}$ can be written as a radial perturbation of the sphere  $\partial B^d_{h}(0)$
\begin{equation*}
\partial \{ \mathfrak d< h \} = \big\{ (1 + \varepsilon \phi_{h}(w)) w+o(\ve), |w| = h \big\}
\end{equation*}
where $\phi_h:\partial B_h(0)\to\R$ describes the first-order radial variation of the boundary. In particular, a necessary condition for the subadditivity of  $\mathfrak d$ is that,  for every $h_1,h_2>0$ such that $h_1+h_2<\Lambda.$
\begin{equation}
\label{Equa:subadd_phi}
h_1 \phi_{h_1}(h_1 \e) + h_2 \phi_{h_2}(h_2 \e) \leq (h_1 + h_2) \phi_{h_1 + h_2}((h_1 + h_2) \e),\quad\forall \e\in \partial B_1(0).
\end{equation}
We now compute the first-order variation. For every $w\in \partial B_h(0)$, set 
\[
w_{\varepsilon}=(1 + \varepsilon \phi_{h}(w)) w+o(\ve)\in \partial \{ \mathfrak d< h \}.
\]
Since $ \mathfrak d(w_{\varepsilon})=|w|=h$, we have
\[
\begin{split}
h&=\max_{|z|+|\bar{z}|\leq \Lambda}\left\{|z|:|w_{\varepsilon}|^2-|z|^2 - \varepsilon \tilde{f}_{\bar{z}}(w,z)\geq 0\right\}\\[2mm]
&=\max_{|z|+|\bar{z}|\leq \Lambda}\left\{|z|:h^2+2\ve h^2\phi_{h}(w)-|z|^2-\varepsilon \tilde{f}_{\bar{z}}(w,z)+o(\varepsilon)\geq 0\right\},
\end{split}
\]
which implies that 
\begin{equation*}
2 h^2 \phi_h(w) - \tilde f_{\bar z}(w,z)  \leq 0,\qquad |z|=h, |\bar{z}|< \Lambda-h.
\end{equation*}
Hence, by a contradiction argument we obtain
\begin{equation}
\label{Equa:phi_angl_cc}
\begin{split}
 \phi_h(w) & =  \frac{1}{2h^2} \inf_{|\bar z|\leq \Lambda-h,|z|=h} \tilde f_{\bar z}(w,z),\qquad w \in \partial B^d_h(0).
\end{split}
\end{equation}
Observe that if  \eqref{Equa:subadd_phi} is not valid for $f$ continuous, then by approximations the same holds for $f \in C^2$. In the next step, we shall construct  a continuous function $f$ such that \eqref{Equa:subadd_phi} fails. 
\medskip

\noindent {\bf 2.} Let $\psi_r:\R^2\to [0,\infty)$ be such that 
\begin{equation*}
\psi_r(q) = \max \{0, r^2 - |q|^2\},\qquad q\in \R^2.
\end{equation*}
For $r>0$ sufficiently small, we define 
\begin{equation*}
\begin{split}
f(q) &= \sum_{i \in \Z} \bigg[ 2 \psi_r \big( q - (10i,0) \big) - \psi_r \big( q - (4,0) - (10i,0) \big) - \psi_r \big( q - (6,0) - (10i,0) \big) \\
& \qquad \qquad - \frac{9}{5} \psi_r \big( q - (5,5) - (10i,0) \big) - \frac{9}{5} \psi_r \big( q - (5,-5) - (10i,0) \big) \bigg].
\end{split}
\end{equation*}
In this case, we claim that    subadditivity condition \eqref{Equa:subadd_phi} fails for $\e=(1,0)$, $h_1=2$ and $h_2=3$, corresponding to the three vectors $(2,0)$, $(3,0)$, and $(5,0)$. Indeed, let's compute the value of $\phi_{5}(5,0), \phi_{3}(3,0)$, and $\phi_{2}(2,0)$.
\begin{itemize}
\item From (\ref{Equa:phi_angl_cc}), it holds
\[
\phi_5(5,0)={1\over 50}\cdot \inf_{|\bar z|\leq \Lambda-5,|z|=5} \left\{f(\bar z + z) + f(\bar z - z) - f(\bar z + (5,0)) - f(\bar z - (5,0))\right\}.
\]
It is fairly easy to see that the worst case is when $z = (0,\pm 5)$ and $\bar z = (\pm 5,0)$ such that 
$$
f(\bar z \pm w) = 2 r^2, \quad f(\bar z \pm z)  = - \frac{9r^2}{5},
$$
and we obtain 
\[
\phi_5(5,0) = \frac{1}{50} \bigg( - \frac{9}{5} r^2 - \frac{9}{5} r^2 - 2 r^2 - 2 r^2 \bigg) = - \frac{19}{125} r^2.
\]
\item For $w = (2,0)$, we have 
\[
\phi_2(2,0)={1\over 8}\cdot \inf_{|\bar z|\leq \Lambda-2,|z|=2} \left\{f(\bar z + z) + f(\bar z - z) - f(\bar z + (2,0)) - f(\bar z - (2,0))\right\}.
\]
For $2r<\sqrt{26}-4$, the circle $\partial B_2(\bar z)$ can touch at most one negative point and at most one positive point. Consequently,
\[
f(\bar z + (2,0)) +f(\bar z - (2,0))\leq r^2,\qquad f(\bar z + z) + f(\bar z - z)\geq -{9r^2\over 5},\qquad |z|=2.
\]
Observe that if  $f(\bar z + (2,0)) +f(\bar z - (2,0))>0$ then $f(\bar z + z) + f(\bar z - z)\geq 0$ for all $|z|=2$. Combining these estimates, we get 
\[
f(\bar z + z) + f(\bar z - z) - f(\bar z + (2,0)) - f(\bar z - (2,0))\geq -{9r^2\over 5},\qquad |z|=2.
\]
The above equality is attained at points $\bar{z}=(5,3)$ and $z=(0,2)$. Hence, 
\[
\phi_2(2,0)=-{9r^2\over 40}.
\]
\item Similarly, for $w=(3,0)$ and $2r<6-\sqrt{26} $, one computes that 
\[
\phi_3(3,0)=-{r^2\over 10}.
\]
\end{itemize}
From the above computations, we obtain
\begin{equation*}
2 \phi_2(2,0) + 3 \phi_3(3,0) = - \frac{9}{20} r^2 - \frac{3}{10} r^2 = - \frac{3}{4} r^2 > - \frac{19}{25} r^2 = 5 \phi_5(5,0),
\end{equation*}
contradicting the subadditivity condition (\ref{Equa:subadd_phi}).
\quad\\

\noindent {\bf Acknowledgements.} This research was partially supported by NSF-DMS 2154201 (K.T. Nguyen).

\end{document}